\documentclass{article}

\usepackage{arxiv}

\usepackage[utf8]{inputenc} 
\usepackage[T1]{fontenc}    
\usepackage{hyperref}       
\usepackage{url}            
\usepackage{booktabs}       
\usepackage{amsfonts}       
\usepackage{nicefrac}       
\usepackage{microtype}      
\usepackage{lipsum}
\usepackage{fancyhdr}       
\usepackage{graphicx}       
\graphicspath{{media/}}     
\usepackage[utf8]{inputenc} 
\usepackage[T1]{fontenc}    
\usepackage{hyperref}       
\usepackage{url}            
\usepackage{booktabs}       
\usepackage{amsfonts}       
\usepackage{nicefrac}       
\usepackage{microtype}      
\usepackage{fancyhdr}       
\usepackage{graphicx}       
\graphicspath{{media/}}     
\usepackage{enumitem}
\usepackage{multirow}
\usepackage{tikz}
\usepackage{subcaption}
\usepackage{caption}
\usepackage{standalone}
\usepackage{xcolor}
\usepackage{changes}
\usepackage{amsmath}
\usepackage{amsthm}

\newtheorem{proposition}{Proposition}
\usepackage{algorithm}
\usepackage{algorithmic}

\newtheorem{definition}{Definition}
\usepackage{setspace}
\usepackage{makecell}
\usepackage{graphicx,tikz} 
\usepackage{natbib}
\usetikzlibrary{arrows.meta,positioning,fit}
\usetikzlibrary{shapes.geometric}

\usetikzlibrary{arrows.meta,fit}
\usepackage{tikz}

\title{Plan-Based Adaptability for \\ Stochastic Resource Allocation}

\author{
  Reem Khir \\
  Purdue University \\
  West Lafayette, IN\\
  \texttt{rkhir@purdue.edu} \\
   \And
  Alan Erera\\
  Georgia Institute of Technology \\
  Atlanta, GA\\
  \texttt{alan.erera@isye.gatech.edu} \\
   \And
  Alejandro Toriello\\
  Georgia Institute of Technology \\
  Atlanta, GA\\
  \texttt{atoriello@isye.gatech.edu} \\
}

\begin{document}
\maketitle

\begin{abstract}
    Real-time analytics enable logistics systems to revise operating plans as demand information becomes known. Dynamic reoptimization can exploit this information, but plan changes may be difficult to implement. We study a form of limited dynamic adaptability that we call \emph{$k$-plan flexibility}, in which an operator prepares a menu of $k$ complete plans in advance and, after observing demand, selects the best-performing alternative. We formulate the menu-design problem in a resource-allocation setting as a stochastic $k$-adaptability problem in which the $k$ plans are optimized jointly across demand scenarios. We strengthen a direct mixed-integer formulation with scenario-specific lower bounds and exploit an equivalent scenario-partition representation to develop a column-generation heuristic and a greedy sequential-refinement heuristic. In a parcel-sorting case study using operational data from an international carrier, a six-plan menu captures, on average, nearly $90\%$ of the improvement achieved by full reoptimization and reduces the expected workload of the busiest sorter by approximately $7\%$ relative to static planning, saving about 24 minutes of sorting time per shift. The approach shifts optimization from real time to advance planning, allowing planners to choose the menu size $k$ to balance responsiveness against the burden of preparing and supporting multiple plans.
\end{abstract}


\section{Introduction}

Resource planning in logistics and production systems typically builds an operating plan in advance based on forecasts or historical data. As execution approaches, updated demand information creates an opportunity for dynamic replanning. Plan revisions can range from targeted adjustments, such as reassigning tasks, rerouting flows, or reconfiguring equipment, to full reoptimization of the entire operating plan. Example applications include adjusting routes before dispatch \citep{erera2009fixed,ledvina2022new} and modifying production quantities after demand forecasts are updated \citep{zheng2019reactive}. Such replanning can improve resource utilization, reduce operating costs, and enhance service performance. Realizing these gains, however, depends not only on how quickly an improved plan can be generated but also on how effectively it can be implemented.

In practice, replanning can require changes in how operational activities are performed and coordinated across the system. At the resource level, workers may need to interpret new instructions or perform unfamiliar tasks, while equipment may require reprogramming and validation. At the system level, even a localized change can propagate across interdependent resources, altering workloads, timing, or assignments elsewhere and triggering further coordinated adjustments. These obstacles have motivated approaches that promote consistency across plan revisions or limit deviations from a baseline plan \citep{groer2009consistent,sungur2010model,lendl2024rescheduling}. Although such restrictions can make plan changes easier to manage, the revised plan is still determined only after demand is observed, potentially leaving little time to prepare for its implementation. The following parcel-sorting example illustrates the practical implications of this limitation.

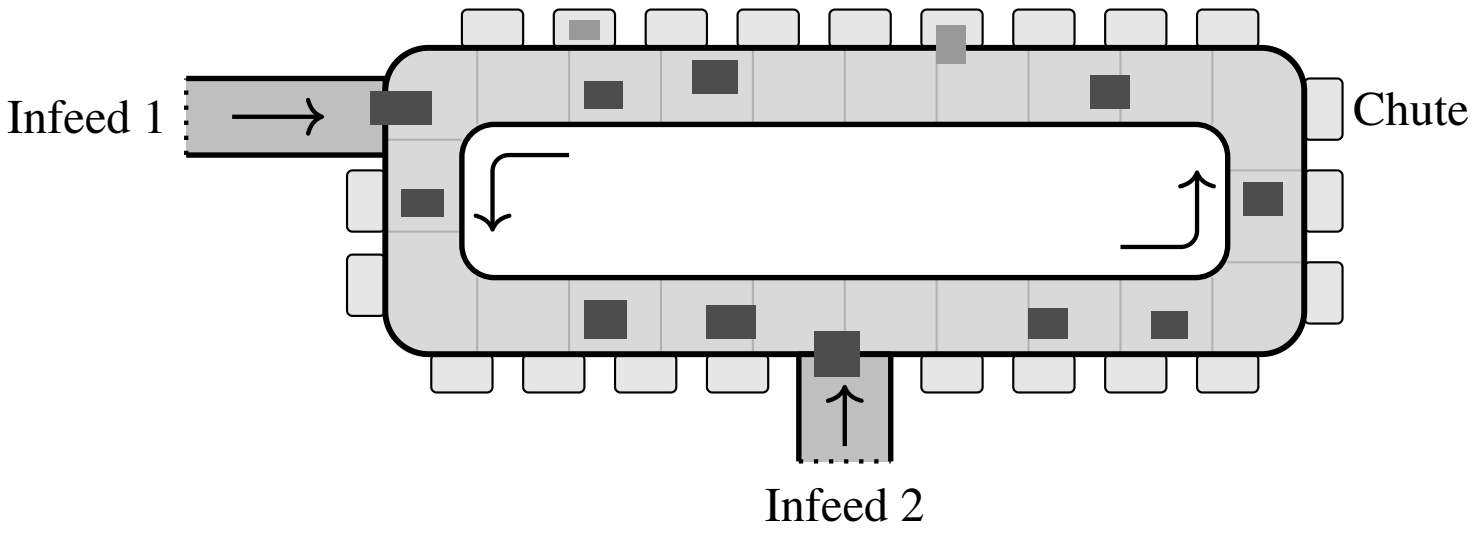
\begin{figure}[ht!]
    \centering
    \begin{tikzpicture}[scale=1, every node/.style={font=\small}]
    \def\w{6}
    \def\h{2} 
    \def\beltThickness{0.5}
    \def\radius{8pt}

    \fill[gray!30, rounded corners=\radius] (0,0) rectangle (\w,\h);
    \fill[white, rounded corners=6pt] 
        (\beltThickness,\beltThickness) rectangle ({\w-\beltThickness},{\h-\beltThickness});

    \foreach \x in {0.6, 1.2, ..., 5.4} {
        \draw[gray!60, line width=0.4pt] (\x,0) -- (\x,\beltThickness);
        \draw[gray!60, line width=0.4pt] (\w-\x,\h) -- (\w-\x,{\h-\beltThickness});
    }
    \foreach \y in {0.6, 1.2, ..., 1.0} {
        \draw[gray!60, line width=0.4pt] (0,{\h-\y}) -- (\beltThickness,{\h-\y});
        \draw[gray!60, line width=0.4pt] (\w,\y) -- ({\w-\beltThickness},\y);
    }
        
    \draw[->, thick, rounded corners=3pt] (4.8, \beltThickness + 0.2) -- ++(0.5, 0) -- ++(0, 0.5);
    \draw[->, thick, rounded corners=3pt] (1.2, {\h - \beltThickness - 0.2}) -- ++(-0.5, 0) -- ++(0, -0.5);

    \fill[gray!50] (-1.3,1.3) rectangle (0,1.8);
    \draw[line width=1pt] (0,1.3) -- (0,1.8);
    \draw[line width=1pt] (-1.3,1.3) -- (0,1.3);
    \draw[line width=1pt] (-1.3,1.8) -- (0,1.8);
    \draw[dotted, line width=0.8pt] (-1.3,1.3) -- (-1.3,1.8);
    \node[left] at (-1.3,1.55) {\footnotesize Infeed 1};
    \draw[->, thick] (-1.0,1.55) -- ++(0.6,0);

    \fill[gray!50] (2.7,-0.7) rectangle (3.3,0);
    \draw[line width=1pt] (2.7,0) -- (3.3,0);
    \draw[line width=1pt] (2.7,0) -- (2.7,-0.7);
    \draw[line width=1pt] (3.3,0) -- (3.3,-0.7);
    \draw[dotted, line width=0.8pt] (2.7,-0.7) -- (3.3,-0.7);
    \node[below] at (3.0,-0.75) {\footnotesize Infeed 2};
    \draw[->, thick] (3.0,-0.6) -- ++(0,0.4);

    \foreach \x in {0.5, 1.1, 1.7, 2.3, 2.9, 3.5, 4.1, 4.7, 5.3} {
        \draw[fill=gray!20, rounded corners=1pt] (\x, \h) rectangle ++(0.4, 0.25);
    }
    \foreach \y in {0.2, 0.8, 1.4} {
        \draw[fill=gray!20, rounded corners=1pt] (\w, \y) rectangle ++(0.25, 0.4);
    }
    \foreach \x in {0.3, 0.9, 1.5, 2.1, 3.5, 4.1, 4.7, 5.3} {
        \draw[fill=gray!20, rounded corners=1pt] (\x, -0.25) rectangle ++(0.4, 0.25);
    }
    \foreach \y in {0.25, 0.8} {
        \draw[fill=gray!20, rounded corners=1pt] (-0.25, \y) rectangle ++(0.25, 0.4);
    }

     \node[left] at (7.2,1.6) {\footnotesize Chute};

    \draw[line width=1.1pt, rounded corners=\radius] (0,0) rectangle (\w,\h);
    \draw[line width=1pt, rounded corners=6pt] 
        (\beltThickness,\beltThickness) rectangle ({\w-\beltThickness},{\h-\beltThickness});

    \fill[black!70] (1.3,0.1) rectangle ++(0.28,0.25);
    \fill[black!70] (2.1,0.1) rectangle ++(0.32,0.22);
    \fill[black!70] (2.8,-0.15) rectangle ++(0.30,0.30);    
    \fill[black!70] (4.2,0.1) rectangle ++(0.26,0.2);
    \fill[black!70] (5.0,0.1) rectangle ++(0.24,0.18);
    \fill[black!70] (5.6,0.9) rectangle ++(0.26,0.22);
    \fill[black!70] (4.6,1.6) rectangle ++(0.26,0.22);
    \fill[black!40] (3.6,1.9) rectangle ++(0.19,0.25);   
    \fill[black!70] (2.0,1.7) rectangle ++(0.3,0.22);
    \fill[black!70] (1.3,1.6) rectangle ++(0.25,0.18);
    \fill[black!40] (1.2,2.05) rectangle ++(0.20,0.13);    
    \fill[black!70] (-0.1,1.5) rectangle ++(0.40,0.22);    
    \fill[black!70] (0.1,0.9) rectangle ++(0.28,0.18);

\end{tikzpicture}
    \caption{Example of an automated cross-belt sorter used in parcel sorting operations.}
    \label{fig:cross-belt-sorter}
\end{figure}

\paragraph{Motivating example.}
Figure~\ref{fig:cross-belt-sorter} depicts an automated conveyor-based sorting system typical of outbound operations at parcel distribution centers. Packages travel along a primary sorter and are diverted into chutes. Each chute is paired with a processing resource responsible for preparing packages for designated outbound trucks. In the resulting resource-allocation problem, each demand class, defined, for example, by a destination or service code, must be assigned in its entirety to one chute-resource pair. Since demand classes typically outnumber available chutes, individual resources may handle several classes. Sort performance therefore depends in part on how evenly workload is distributed across resources. The outbound sort is complete only when the busiest resource finishes its assigned work; an uneven assignment can consequently delay completion and jeopardize scheduled truck departures \citep{novoa2018flow,vanheusden2020operational}.

Traditionally, static sort plans are constructed from demand forecasts based on historical data and programmed several weeks in advance for each day and work shift \citep{khir2023robust,khir2021two}. As more accurate package-volume information becomes available closer to the start of the shift, operators have an opportunity to rebalance assignments before execution. Revising the plan, however, may require extensive operational changes. In automated systems, revised destination-to-chute mappings involve reprogramming and validation; in manual or semi-automated systems, workers may need to relearn assignments. Reassigning a destination may also disrupt established package flows to the corresponding outbound door, triggering changes to internal transfer paths and dock coordination. These changes can increase worker errors, introduce operational instability, and generate efficiency losses that make full reoptimization impractical even when a revised plan can be computed in time. Taken together, these considerations motivate the following question: \emph{How much adaptability should be built into a planning system, and how should that adaptability be structured and exercised?}

We address this question by proposing \emph{$k$-plan flexibility}, a form of adaptability based on plan selection rather than plan modification. Before demand is observed, a menu of $k$ complete, system-wide operating plans is constructed; after demand is observed, the plan with the best predicted performance is selected and executed. We study this concept in a stochastic resource-allocation setting, where each plan assigns each demand class to a resource subject to operational requirements. Preparing the plans in advance allows the operation to complete equipment programming and validation and gives workers time to become familiar with the associated assignments. The menu structure determines how adaptability is exercised, while the choice of $k$ determines how much adaptability the operation is willing to support, reflecting the tradeoff between responsiveness to realized demand and the burden of preparing and maintaining multiple plans.

From an optimization perspective, the menu-design problem underlying \emph{$k$-plan flexibility} is a stochastic variant of $k$-adaptability, also known as finite adaptability~\citep{bertsimas2010finite,buchheim2019k,malaguti2022k}, in which $k$ candidate decisions are fixed before the uncertainty is resolved and the best feasible candidate is implemented afterward. In many finite-adaptability models, a common first-stage design is paired with $k$ candidates that specify only the decisions that remain adjustable. In \emph{$k$-plan flexibility}, no common first-stage design is retained: the operation prepares a menu of $k$ complete, system-wide operating plans, and recourse consists of an all-or-nothing choice among them. Static planning corresponds to $k=1$, whereas full reoptimization permits a separate scenario-optimal plan for each modeled demand scenario. For intermediate values of $k$, the resulting menu-design problem is inherently combinatorial; the plans must be optimized jointly, and the value of each depends on how it complements the others.

\paragraph{Contributions.}
This paper makes the following contributions.

\begin{enumerate}

    \item We introduce \emph{$k$-plan flexibility}, a menu-based form of limited adaptability, and study the corresponding menu-design problem in a stochastic resource-allocation setting. We cast the problem as an instance of stochastic $k$-adaptability, derive a direct mixed-integer programming (MIP) formulation, and strengthen it using scenario-specific lower bounds. We benchmark menu performance against static planning, which uses a single plan across all scenarios, and full reoptimization, which uses a separately optimized plan for each scenario. Their expected costs provide upper and lower bounds, respectively, on the expected cost of an optimal $k$-plan menu. The difference between these bounds defines the \emph{adaptability gap}, which measures the expected savings attainable through full reoptimization relative to static planning.

    \item We exploit an equivalent scenario-partition formulation that represents a $k$-plan menu as a partition of the demand scenarios into at most $k$ groups, with one common plan optimized for each group. Pooling scenarios under a common plan creates a compromise: the increase in expected cost relative to assigning each scenario its own optimal plan is the group’s \emph{pooling loss}. For an optimal $k$-plan menu, the group-level pooling losses sum exactly to the portion of the adaptability gap that the menu does not recover. This simple identity shows how each scenario group contributes to the menu’s unrecovered adaptability gap and provides a principled basis for analyzing menu performance and guiding menu search.

    \item Building on this structure, we develop two heuristics for menu construction. The column-generation heuristic searches broadly over scenario groups and supplements its standard pricing routine with \emph{menu-induced template pricing}; this enhancement uses a feasible integer menu to coordinate the search for columns that work well together in a $k$-plan menu. The sequential-refinement heuristic uses a pooling-loss-based score to identify the scenario group contributing most to the menu’s unrecovered adaptability gap. It then replaces the group’s common plan with two new plans, expanding the menu one plan at a time.
    
    \item We evaluate the framework in a parcel-sorting application using operational data from a major carrier and show that a small menu can deliver substantial operational benefits. Across the test instances, a six-plan menu recovers nearly $90\%$ of the adaptability gap on average and reduces the expected workload of the busiest sorter by approximately $7\%$ relative to static planning. At the carrier’s processing rate, this reduction corresponds to approximately 24 minutes of sorting time per shift. These gains persist when the fixed menus are evaluated on a separate set of demand realizations not used in menu construction. We also find that the marginal benefits of expanding the menu vary across operating settings, suggesting that the choice of $k$ should reflect the tradeoff between additional workload reductions and the effort required to prepare and support another plan. Together, these findings support $k$-plan flexibility as a practical middle ground between static planning and full reoptimization in resource-allocation settings.

\end{enumerate}

The remainder of the paper is organized as follows. Section~\ref{sec:related-work} reviews the related literature. Section~\ref{sec:problem-description} defines the $k$-plan menu-design problem, and Section~\ref{sec:problem-modeling} develops its formulations, benchmarks, and pooling-loss decomposition. Section~\ref{sec:approaches} presents the solution approaches considered in the paper. Section~\ref{sec:case-study} reports the parcel-sorting case study, and Section~\ref{sec:conclusion} summarizes our findings and discusses directions for future research.

\section{Related Literature}
\label{sec:related-work}

Our work connects two streams of literature: an operational stream on plan stability and limited flexibility, and a methodological stream on finite adaptability. The former examines how to preserve consistency by limiting changes to decisions after uncertainty is revealed, whereas the latter examines how to design a finite set of candidate decisions in advance and select among them once uncertainty is observed.

\subsection{Plan Stability and Limited Operational Flexibility}

One line of work promotes plan stability by constraining or penalizing deviations from an existing plan. In consistent vehicle routing, for example, routes are replanned as daily demand changes, subject to consistency requirements that preserve each recurring customer's driver assignment and approximate service time across days \citep{groer2009consistent,kovacs2014vehicle}. Similar restrictions appear in machine scheduling, where schedules revised for new orders seek to keep jobs close to their planned completion times \citep{lendl2024rescheduling}, and in parcel load planning, where deviations between revised outbound-terminal loading decisions and those in a master plan are penalized \citep{ojha2025outbound}. Across these applications, the revised plan responds to new information, while departures from the existing plan are constrained or penalized.

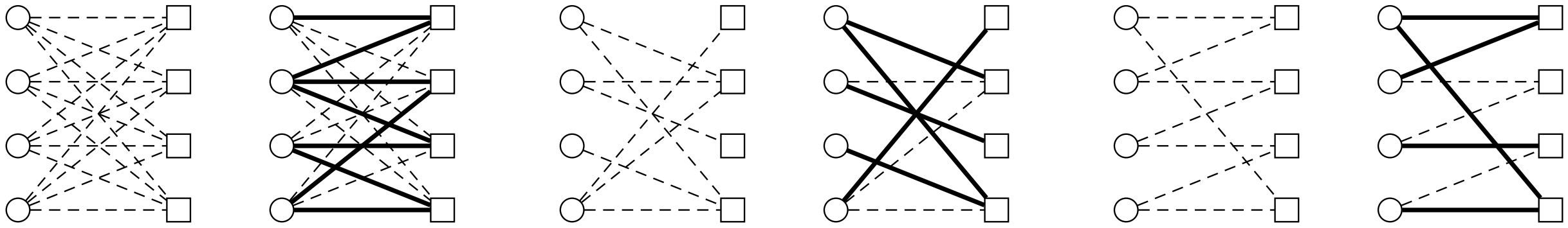
\begin{figure}[ht!]
    \centering
    \begin{minipage}{15cm}
\centering

\begin{minipage}[t]{0.31\linewidth}
\centering

\begin{minipage}[t]{0.47\linewidth}
\centering
\begin{tikzpicture}[
    xscale=0.75,
    yscale=0.60,
    every node/.style={scale=0.55}
]
    \foreach \y in {4,3,2,1} {
        \node[draw,circle,minimum size=4mm,fill=white]
            (L\y) at (0,\y) {};
        \node[draw,rectangle,minimum size=4mm,fill=white]
            (R\y) at (2,\y) {};
    }

    \foreach \i in {1,2,3,4} {
        \foreach \j in {1,2,3,4} {
            \draw[densely dashed] (L\i) -- (R\j);
        }
    }
\end{tikzpicture}
\end{minipage}%
\hfill
\begin{minipage}[t]{0.47\linewidth}
\centering
\begin{tikzpicture}[
    xscale=0.75,
    yscale=0.60,
    every node/.style={scale=0.55}
]
    \foreach \y in {4,3,2,1} {
        \node[draw,circle,minimum size=4mm,fill=white]
            (L\y) at (0,\y) {};
        \node[draw,rectangle,minimum size=4mm,fill=white]
            (R\y) at (2,\y) {};
    }

    \foreach \i in {1,2,3,4} {
        \foreach \j in {1,2,3,4} {
            \draw[densely dashed,thin] (L\i) -- (R\j);
        }
    }

    \draw[very thick] (L4) -- (R4);
    \draw[very thick] (L3) -- (R4);
    \draw[very thick] (L3) -- (R3);
    \draw[very thick] (L3) -- (R2);
    \draw[very thick] (L2) -- (R2);
    \draw[very thick] (L2) -- (R1);
    \draw[very thick] (L1) -- (R1);
    \draw[very thick] (L1) -- (R3);
\end{tikzpicture}
\end{minipage}

\vskip 5pt

{\small
\textbf{(a)} \textit{Fully} flexible system
}

\end{minipage}%
\hfill
\begin{minipage}[t]{0.31\linewidth}
\centering

\begin{minipage}[t]{0.47\linewidth}
\centering
\begin{tikzpicture}[
    xscale=0.75,
    yscale=0.60,
    every node/.style={scale=0.55}
]
    \foreach \y in {4,3,2,1} {
        \node[draw,circle,minimum size=4mm,fill=white]
            (L\y) at (0,\y) {};
        \node[draw,rectangle,minimum size=4mm,fill=white]
            (R\y) at (2,\y) {};
    }

    \draw[densely dashed] (L4) -- (R3);
    \draw[densely dashed] (L3) -- (R3);
    \draw[densely dashed] (L3) -- (R2);
    \draw[densely dashed] (L2) -- (R1);
    \draw[densely dashed] (L1) -- (R1);
    \draw[densely dashed] (L1) -- (R4);
    \draw[densely dashed] (L1) -- (R3);
    \draw[densely dashed] (L4) -- (R1);
\end{tikzpicture}
\end{minipage}%
\hfill
\begin{minipage}[t]{0.47\linewidth}
\centering
\begin{tikzpicture}[
    xscale=0.75,
    yscale=0.60,
    every node/.style={scale=0.55}
]
    \foreach \y in {4,3,2,1} {
        \node[draw,circle,minimum size=4mm,fill=white]
            (L\y) at (0,\y) {};
        \node[draw,rectangle,minimum size=4mm,fill=white]
            (R\y) at (2,\y) {};
    }

    \draw[densely dashed,thin] (L4) -- (R3);
    \draw[densely dashed,thin] (L3) -- (R3);
    \draw[densely dashed,thin] (L3) -- (R2);
    \draw[densely dashed,thin] (L2) -- (R1);
    \draw[densely dashed,thin] (L1) -- (R1);

    \draw[very thick] (L4) -- (R3);
    \draw[very thick] (L3) -- (R2);
    \draw[very thick] (L2) -- (R1);
    \draw[very thick] (L1) -- (R4);
    \draw[very thick] (L4) -- (R1);

    \draw[densely dashed,thin] (L1) -- (R3);
\end{tikzpicture}
\end{minipage}

\vskip 5pt

{\small
\textbf{(b)} \textit{Partially} flexible system
}

\end{minipage}%
\hfill
\begin{minipage}[t]{0.31\linewidth}
\centering

\begin{minipage}[t]{0.47\linewidth}
\centering
\begin{tikzpicture}[
    xscale=0.75,
    yscale=0.60,
    every node/.style={scale=0.55}
]
    \foreach \y in {4,3,2,1} {
        \node[draw,circle,minimum size=4mm,fill=white]
            (L\y) at (0,\y) {};
        \node[draw,rectangle,minimum size=4mm,fill=white]
            (R\y) at (2,\y) {};
    }

    \draw[densely dashed] (L1) -- (R1);
    \draw[densely dashed] (L1) -- (R2);
    \draw[densely dashed] (L2) -- (R2);
    \draw[densely dashed] (L2) -- (R3);
    \draw[densely dashed] (L3) -- (R3);
    \draw[densely dashed] (L3) -- (R4);
    \draw[densely dashed] (L4) -- (R4);
    \draw[densely dashed] (L4) -- (R1);
\end{tikzpicture}
\end{minipage}%
\hfill
\begin{minipage}[t]{0.47\linewidth}
\centering
\begin{tikzpicture}[
    xscale=0.75,
    yscale=0.60,
    every node/.style={scale=0.55}
]
    \foreach \y in {4,3,2,1} {
        \node[draw,circle,minimum size=4mm,fill=white]
            (L\y) at (0,\y) {};
        \node[draw,rectangle,minimum size=4mm,fill=white]
            (R\y) at (2,\y) {};
    }

    \draw[very thick] (L1) -- (R1);
    \draw[densely dashed,thin] (L1) -- (R2);

    \draw[very thick] (L2) -- (R2);
    \draw[densely dashed,thin] (L2) -- (R3);

    \draw[densely dashed,thin] (L3) -- (R3);
    \draw[very thick] (L3) -- (R4);

    \draw[very thick] (L4) -- (R4);
    \draw[very thick] (L4) -- (R1);
\end{tikzpicture}
\end{minipage}

\vskip 5pt

{\small
\textbf{(c)} \textit{Partially} flexible system,\\[-1pt]
long chain
}

\end{minipage}

\end{minipage}
    \caption{Adaptation under process-flexibility designs. In each pair, dashed edges denote
    the capability links selected before demand is known and bold edges denote
    example allocation supported by those links after demand is observed.}
    \label{fig:traditional-flexibility}
\end{figure}

A second line of work limits adaptation by specifying in advance the capabilities or local alternatives that may be used after demand is realized. In production systems, \cite{jordan1995principles} study process-flexibility designs in which a bipartite network specifies which resources can serve which products; after demand is observed, production can be continuously allocated only over the installed links. Their computational study shows that sparse, carefully designed networks can recover much of the performance of full connectivity. Subsequent work provides theoretical support for this finding and characterizes the conditions under which sparse designs perform well \citep{chou2010design,simchi2012understanding}. Figure~\ref{fig:traditional-flexibility} illustrates examples of these ideas.

Similar principles appear in transportation planning, where flexibility is embedded in a small set of predefined alternatives. \cite{erera2009fixed} assign each customer to a primary and a backup planned route, allowing selected customers to move to their backup routes after demand is realized to reduce cost or restore feasibility. In freight load planning, \cite{baubaid2021value} replace a prescribed next terminal with a small set of eligible alternatives and find that two or three alternatives can yield savings comparable to unrestricted terminal choice. Across these studies, adaptation remains possible, but only through local capabilities or alternatives selected in advance.

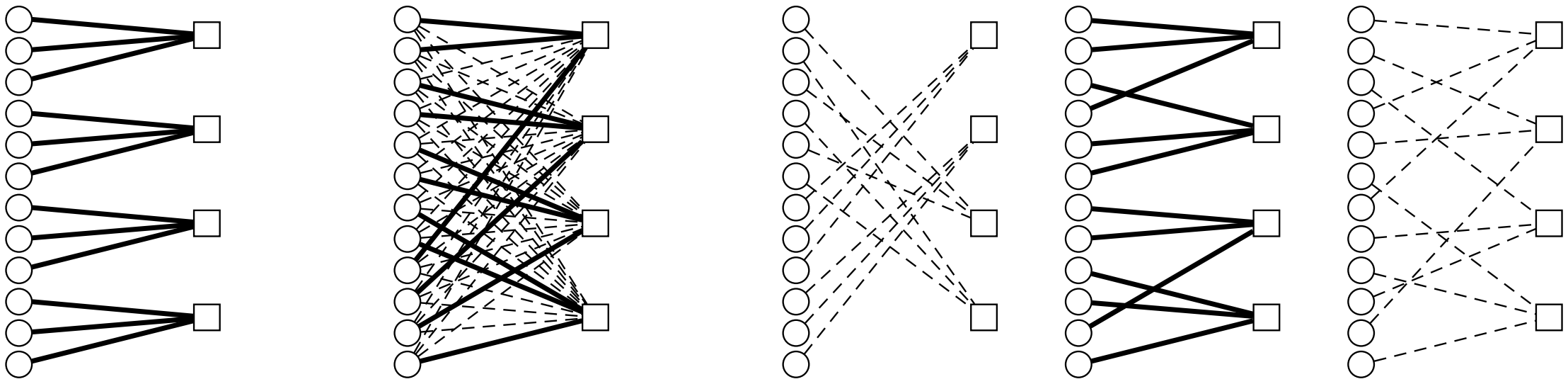
\begin{figure}[ht!]
\centering
\begin{minipage}{15cm}
\centering

\foreach \graphnum in {1,2,3,4,5} {%
\begin{minipage}[t]{0.18\linewidth}
\centering

\begin{tikzpicture}[
    scale=0.38,
    every node/.style={scale=0.55}
]

\foreach \i in {1,...,12} {
    \node[
        draw,
        circle,
        minimum size=4mm
    ] (P\i) at (0,-\i*0.7) {};
}

\foreach \j in {1,...,4} {
    \pgfmathsetmacro\y{-(3*\j - 1.5)*0.7}
    \node[
        draw,
        rectangle,
        minimum size=4mm
    ] (R\j) at (4.2,\y) {};
}

\ifnum\graphnum=1
    \foreach \j [
        evaluate=\j as \start using {3*(\j-1)+1}
    ] in {1,...,4} {
        \pgfmathtruncatemacro\end{\start+2}
        \foreach \i in {\start,...,\end} {
            \draw[very thick] (P\i) -- (R\j);
        }
    }
\fi

\ifnum\graphnum=2
    \foreach \i in {1,...,12} {
        \foreach \j in {1,...,4} {
            \draw[densely dashed,thin]
                (P\i) -- (R\j);
        }
    }

    \draw[very thick] (P1)  -- (R1);
    \draw[very thick] (P2)  -- (R1);
    \draw[very thick] (P3)  -- (R2);
    \draw[very thick] (P4)  -- (R2);
    \draw[very thick] (P5)  -- (R3);
    \draw[very thick] (P6)  -- (R3);
    \draw[very thick] (P7)  -- (R4);
    \draw[very thick] (P8)  -- (R4);
    \draw[very thick] (P9)  -- (R1);
    \draw[very thick] (P10) -- (R2);
    \draw[very thick] (P11) -- (R3);
    \draw[very thick] (P12) -- (R4);
\fi

\ifnum\graphnum=3
    \draw[densely dashed,thin] (P10) -- (R2);
    \draw[densely dashed,thin] (P11) -- (R2);
    \draw[densely dashed,thin] (P12) -- (R2);

    \draw[densely dashed,thin] (P7) -- (R1);
    \draw[densely dashed,thin] (P8) -- (R1);
    \draw[densely dashed,thin] (P9) -- (R1);

    \draw[densely dashed,thin] (P4) -- (R4);
    \draw[densely dashed,thin] (P5) -- (R3);
    \draw[densely dashed,thin] (P6) -- (R4);

    \draw[densely dashed,thin] (P1) -- (R3);
    \draw[densely dashed,thin] (P2) -- (R4);
    \draw[densely dashed,thin] (P3) -- (R3);
\fi

\ifnum\graphnum=4
    \draw[very thick] (P1)  -- (R1);
    \draw[very thick] (P2)  -- (R1);
    \draw[very thick] (P4)  -- (R1);

    \draw[very thick] (P3)  -- (R2);
    \draw[very thick] (P5)  -- (R2);
    \draw[very thick] (P6)  -- (R2);

    \draw[very thick] (P7)  -- (R3);
    \draw[very thick] (P8)  -- (R3);
    \draw[very thick] (P11) -- (R3);

    \draw[very thick] (P9)  -- (R4);
    \draw[very thick] (P10) -- (R4);
    \draw[very thick] (P12) -- (R4);
\fi

\ifnum\graphnum=5
    \draw[densely dashed,thin] (P1) -- (R1);
    \draw[densely dashed,thin] (P4) -- (R1);
    \draw[densely dashed,thin] (P7) -- (R1);

    \draw[densely dashed,thin] (P2)  -- (R2);
    \draw[densely dashed,thin] (P5)  -- (R2);
    \draw[densely dashed,thin] (P11) -- (R2);

    \draw[densely dashed,thin] (P3)  -- (R3);
    \draw[densely dashed,thin] (P8)  -- (R3);
    \draw[densely dashed,thin] (P10) -- (R3);

    \draw[densely dashed,thin] (P6)  -- (R4);
    \draw[densely dashed,thin] (P9)  -- (R4);
    \draw[densely dashed,thin] (P12) -- (R4);
\fi

\end{tikzpicture}
\end{minipage}%
%
\ifnum\graphnum=1
    \hspace{0.04\linewidth}%
\fi
%
\ifnum\graphnum=2
    \hspace{0.04\linewidth}%
\fi
%
\ifnum\graphnum=3
    \hspace{-0.02\linewidth}%
\fi
\ifnum\graphnum=4
    \hspace{-0.02\linewidth}%
\fi
}%

\par
\vspace{0.5em}

\begin{minipage}{\linewidth}
\centering

\begin{minipage}[t]{0.18\linewidth}
    \centering
    \makebox[\linewidth][c]{\small (a) No Flexibility}
\end{minipage}%
\hspace{0.04\linewidth}%
\begin{minipage}[t]{0.18\linewidth}
    \centering
    \makebox[\linewidth][c]{\small (b) Full Flexibility}
\end{minipage}%
\hspace{0.04\linewidth}%
\begin{minipage}[t]{0.50\linewidth}
    \centering
    \makebox[\linewidth][c]{\small (c) Proposed $k$-Plan Flexibility}
\end{minipage}

\end{minipage}

\end{minipage}
\caption{Adaptation under $k$-plan flexibility. A menu of $k$ complete
assignment plans is prepared before demand is known; once demand is
observed, one plan is selected and executed in its entirety.}
\label{fig:k-adapt-flexibility}
\end{figure}

Taken together, these streams limit adaptation either by controlling departures from an existing plan or by predetermining the local options available before demand is observed. Our framework contributes to the latter stream by structuring adaptability at the level of complete, system-wide plans rather than individual resource- or demand-level decisions. This distinction is particularly relevant in tightly coupled systems, where changing one decision can require coordinated changes to others; we demonstrate the operational value of this plan-level approach through computational experiments based on the parcel-sorting application that motivates our study. Figure~\ref{fig:k-adapt-flexibility} illustrates the idea in our resource-allocation setting.

\subsection{Finite Adaptability in Optimization}

Finite adaptability, commonly referred to as \emph{$k$-adaptability}, provides the mathematical foundation for our framework. \cite{bertsimas2010finite} introduced the approach to improve computational tractability in multistage adjustable robust optimization. In the two-stage setting relevant here, a common first-stage decision is typically paired with $k$ candidate recourse decisions specified in advance. Once uncertainty is observed, the feasible candidate with the lowest realized cost is implemented. Despite limiting recourse to finitely many candidates, the resulting problem remains computationally difficult: even special cases of 2-adaptability are NP-hard \citep{bertsimas2010finite}. Discrete recourse introduces further computational challenges, motivating specialized formulations and solution methods \citep{hanasusanto2015k,subramanyam2020k}.

Most research on $k$-adaptability takes a robust approach, selecting the $k$ candidates to protect against worst-case uncertainty realizations \citep{yanikouglu2019survey}. A smaller stochastic stream instead evaluates candidate sets by their expected cost. Within this stream, \cite{buchheim2019k} consider objective uncertainty with no first-stage decision, as in our setting, and develop methods for unconstrained-binary, shortest-path, and spanning-tree problems. \cite{malaguti2022k} allow uncertainty in both the objective and the feasible set and develop compact and set-partitioning formulations, together with an exact branch-and-price method, for maximum-flow, knapsack, and multidimensional-knapsack problems. Collectively, these studies establish the methodological foundations of stochastic $k$-adaptability, with computational evaluations based on randomly generated combinatorial benchmarks.

We build on this stream by developing $k$-plan flexibility as a mechanism for structuring adaptability in resource-allocation systems. We cast the underlying menu-design problem as an instance of stochastic $k$-adaptability, with each candidate representing a complete operating plan. Drawing on existing partitioning views that associate each plan with a group of scenarios, we exploit the additive structure of expected cost to quantify each group’s contribution to the gap from full reoptimization. This group-level perspective supports both the assessment of the value of limited adaptability and the development of computationally efficient approaches for constructing and expanding menus. The paper thus connects stochastic $k$-adaptability to the value and design of operational flexibility: how much of the benefit of full reoptimization can a small menu capture, and how can such a menu be constructed and expanded?

\section{Problem Description}
\label{sec:problem-description}

We study the value of limited flexibility in a two-stage stochastic resource-allocation problem. Flexibility is represented by a menu of $k$ assignment plans that can be used to respond to uncertain demand.

\paragraph{Planning setting.}
Each planning instance represents a single operating period within a recurring operational setting. The setting may be defined by a particular facility, day of the week, work shift, or combination of these characteristics. During this period, a finite set of resources $\mathcal{U}$ is available to serve demand from a finite set of classes $\mathcal{V}$.

Demand is uncertain when planning decisions are made. Its possible realizations are represented by a finite scenario set $\Omega$. Each scenario $\omega\in\Omega$ occurs with probability $p_\omega>0$, where $\sum_{\omega\in\Omega}p_\omega=1,$ and specifies a demand vector
$$
\mathbf d^\omega := (d_{v\omega})_{v\in\mathcal V},
\qquad d_{v\omega}\geq 0.
$$

The component $d_{v\omega}$ denotes the demand quantity for class $v$ under scenario $\omega$ and equals zero if no demand from that class occurs. The scenarios, their associated demand vectors, and their probabilities are model inputs that may be derived from historical observations or forecasts for the relevant operating setting.

\begin{figure}[htbp]
\centering

\begingroup
\definecolor{linegray}{HTML}{777777}
\definecolor{panelgray}{HTML}{F7F8F8}

\begin{tikzpicture}[
  font=\small,
  flow/.style={
    -{Latex[length=2mm,width=1.3mm]},
    line width=.75pt,
    draw=linegray
  },
  menurow/.style={
    draw=black!20,
    fill=white,
    rounded corners=1pt,
    minimum width=3.18cm,
    minimum height=.38cm,
    text width=2.84cm,
    align=left,
    inner xsep=5pt,
    inner ysep=1.5pt,
    font=\footnotesize
  },
  selectrow/.style={
    draw=black!20,
    fill=white,
    rounded corners=1pt,
    minimum width=1.48cm,
    minimum height=.27cm,
    text width=1.18cm,
    align=left,
    inner xsep=3.5pt,
    inner ysep=1pt,
    font=\scriptsize
  },
  chosenrow/.style={
    selectrow,
    draw=black!65,
    fill=black!6,
    line width=.9pt,
    text=black
  },
  selectedflow/.style={
    -{Latex[length=2mm,width=1.3mm]},
    line width=.9pt,
    draw=black!65
  },
  loadbar/.style={
    draw=black!35,
    fill=white,
    rounded corners=.5pt,
    line width=.55pt
  }
]

\node[font=\bfseries] at (2.10,2.94)
  {Prepare};

\draw[
  draw=black!32,
  fill=panelgray,
  rounded corners=2pt
] (.25,.28) rectangle (3.95,2.54);

\draw[draw=black!25]
  (.25,2.24) -- (3.95,2.24);

\foreach \x in {.47,.64,.81}
  \fill[black!28] (\x,2.39) circle (.043);

\node[menurow] at (2.10,1.96)
  {Plan 1};

\node[menurow] at (2.10,1.49)
  {Plan 2};

\node[font=\footnotesize,text=black!50] at (2.10,1.10)
  {$\vdots$};

\node[menurow] at (2.10,.55)
  {Plan $k$};

\draw[flow]
  (3.95,1.55) -- (5.79,1.55);

\begin{scope}[xshift=12mm]

\draw[dashed,draw=black!35]
  (4.42,-.07) -- (4.42,2.70);

\draw[draw=black!45]
  (8.63,-.07) -- (8.63,2.70);

\node[font=\bfseries] at (6.50,2.94)
  {Observe \& Select};

\node[font=\bfseries] at (11.47,2.94)
  {Execute};

\draw[
  draw=black!35,
  fill=white,
  line width=.65pt
] (5.20,1.55) circle (.61);

\draw[draw=black!45,line width=.5pt]
  (4.88,1.32) -- (5.53,1.32);

\foreach \x/\h in {
  4.94/.24,
  5.06/.39,
  5.18/.18,
  5.30/.46,
  5.42/.31
}
  \fill[black!38] (\x,1.32) rectangle +(0.075,\h);

\node[font=\scriptsize] at (5.20,.72)
  {Demand};

\draw[
  draw=black!28,
  fill=panelgray,
  rounded corners=1.5pt
] (6.50,.66) rectangle (8.26,2.18);

\node[selectrow] at (7.38,1.95)
  {Plan 1};

\node[chosenrow] at (7.38,1.55)
  {Plan 2};

\draw[
  draw=black!65,
  line width=.9pt,
  line cap=round,
  line join=round
] (7.85,1.53) --
  (7.91,1.47) --
  (8.01,1.60);

\node[font=\scriptsize,text=black!50] at (7.38,1.22)
  {$\vdots$};

\node[selectrow] at (7.38,.88)
  {Plan $k$};

\draw[flow]
  (5.81,1.55) -- (6.50,1.55);

\begin{scope}[xshift=6.8mm]
\draw[
  draw=black!32,
  fill=panelgray,
  rounded corners=1.5pt,
  line width=.65pt
] (8.32,.43) rectangle (13.26,2.43);

\draw[draw=black!28,line width=.55pt]
  (8.32,2.10) -- (13.26,2.10);

\draw[draw=black!25,line width=.55pt]
  (8.32,.78) -- (13.26,.78);

\node[font=\footnotesize] at (10.79,2.265)
  {Plan 2};

\begin{scope}[xshift=4.2mm]

\node[font=\scriptsize,anchor=east] at (9.62,1.77)
  {Resource 1};

\node[font=\scriptsize,anchor=east] at (9.62,1.45)
  {Resource 2};

\node[font=\scriptsize,anchor=east] at (9.62,1.13)
  {Resource 3};

\draw[loadbar]
  (9.76,1.65) rectangle (12.62,1.88);

\draw[loadbar]
  (9.76,1.33) rectangle (12.62,1.56);

\draw[loadbar]
  (9.76,1.01) rectangle (12.62,1.24);

\fill[black!10]
  (9.77,1.66) rectangle (12.03,1.87);

\fill[black!10]
  (9.77,1.34) rectangle (12.32,1.55);

\fill[black!10]
  (9.77,1.02) rectangle (11.91,1.23);

\foreach \x in {10.35,10.96,11.51}
  \draw[white,line width=.55pt]
    (\x,1.66) -- (\x,1.87);

\foreach \x in {10.29,10.87,11.58}
  \draw[white,line width=.55pt]
    (\x,1.34) -- (\x,1.55);

\foreach \x in {10.48,11.18}
  \draw[white,line width=.55pt]
    (\x,1.02) -- (\x,1.23);

\node[font=\tiny,text=black!65] at (10.06,1.765)
  {$d_1$};

\node[font=\tiny,text=black!65] at (10.65,1.765)
  {$d_4$};

\node[font=\tiny,text=black!65] at (11.23,1.765)
  {$d_7$};

\node[font=\tiny,text=black!65] at (11.77,1.765)
  {$\cdots$};

\node[font=\tiny,text=black!65] at (10.03,1.445)
  {$d_2$};

\node[font=\tiny,text=black!65] at (10.58,1.445)
  {$d_5$};

\node[font=\tiny,text=black!65] at (11.22,1.445)
  {$d_8$};

\node[font=\tiny,text=black!65] at (11.94,1.445)
  {$\cdots$};

\node[font=\tiny,text=black!65] at (10.12,1.125)
  {$d_3$};

\node[font=\tiny,text=black!65] at (10.82,1.125)
  {$d_6$};

\node[font=\tiny,text=black!65] at (11.55,1.125)
  {$\cdots$};

\end{scope}

\node[font=\scriptsize,text=black!65] at (10.79,.60)
  {Fixed assignment};
\end{scope}

\draw[selectedflow]
  (8.26,1.55) -- (9.00,1.55);

\draw[flow]
  (3.98,.05) -- (14.11,.05);

\node[font=\footnotesize] at (6.50,-.32)
  {Shortly before operation};

\node[font=\footnotesize] at (11.47,-.32)
  {Operating period};

\end{scope}

\draw[draw=linegray,line width=.75pt]
  (.10,.05) -- (4.39,.05);

\draw[draw=linegray,line width=.75pt]
  (4.65,-.03) -- (4.75,.13);

\draw[draw=linegray,line width=.75pt]
  (4.82,-.03) -- (4.92,.13);

\node[font=\footnotesize] at (2.05,-.32)
  {Advance preparation};

\end{tikzpicture}
\endgroup
\caption{Decision sequence under $k$-plan flexibility. Plans are prepared in advance, one plan is selected after demand is observed, and the selected assignment is executed as is during the operating period.}
\label{fig:k-plan-overview}
\end{figure}
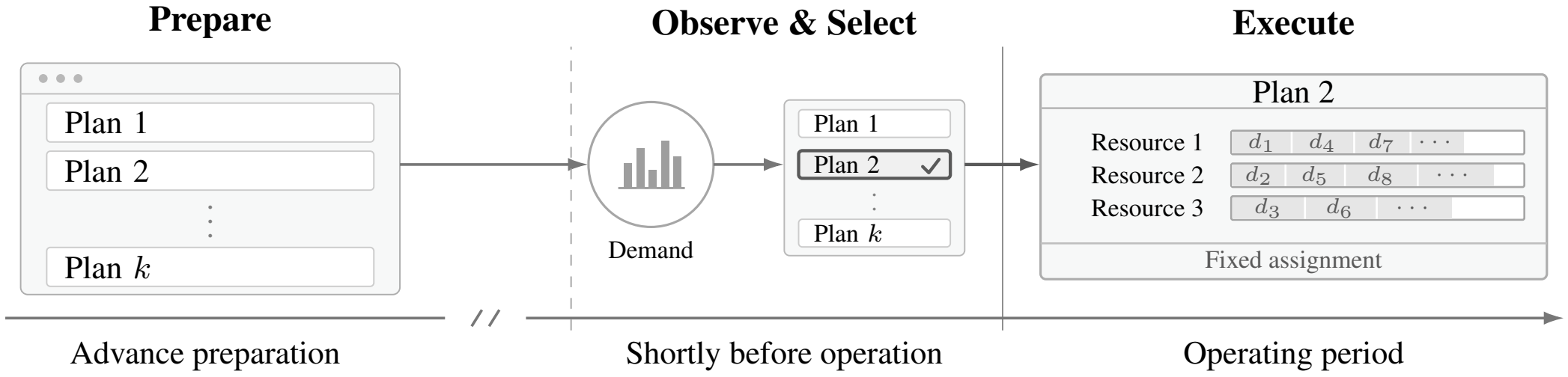

The planner constructs a menu of candidate plans before demand is observed. After the complete demand vector is known, one plan is selected from the menu. The class-to-resource assignment specified by the selected plan then remains unchanged throughout the operating period. Figure~\ref{fig:k-plan-overview} summarizes this decision sequence.

The remainder of this section formalizes these decisions. We first define the feasible plans and the menu constructed in advance, and then formulate scenario-dependent plan selection and menu evaluation.

\paragraph{First-stage menu design.}
Before demand is observed, the planner constructs a menu of $k$ plans as part of the advance-preparation step in Figure~\ref{fig:k-plan-overview}. Let $\mathcal{K}$ index these plans, with $|\mathcal{K}|=k$. For each plan $\ell\in\mathcal{K}$, let $x_{uv}^{\ell}=1$ if demand class $v\in\mathcal{V}$ is assigned to resource $u\in\mathcal{U}$, and let $x_{uv}^{\ell}=0$ otherwise. A complete plan assigns each demand class to exactly one resource. The feasible set for a single plan is
$$
\mathcal{X}
:=
\left\{
x\in\{0,1\}^{|\mathcal{U}||\mathcal{V}|}:
\sum_{u\in\mathcal{U}}x_{uv}=1
\quad \forall v\in\mathcal{V},
\quad
Ax\leq b
\right\}.
$$

The assignment equalities require each demand class, and its entire workload, to be assigned to a single resource. This restriction reflects settings in which splitting a class across resources would require additional coordination, handling, or consolidation. It also isolates the value of the prepared menu by ensuring that performance improvements arise from the quality and composition of its plans, rather than from the additional flexibility of redistributing demand across resources.

The constraints $Ax\leq b$ encode deterministic, instance-specific requirements such as nominal capacity limits, cardinality restrictions, compatibility rules, and policy constraints. We assume that these requirements admit a linear representation in the assignment variables and that $\mathcal{X}$ is nonempty. The first-stage decision is therefore a menu of $k$ feasible plans,
$$
\mathbf{x}=(x^1,\ldots,x^k)\in\mathcal{X}^k.
$$

Let $f(x^1,\ldots,x^k)$ denote the direct cost of constructing the menu in the first stage. In our setting, plans represent alternative operational policies rather than distinct physical or contractual commitments. Expanding the menu therefore incurs no direct cost, so we set $f(\cdot)=0$ for every feasible menu. Larger menus may nevertheless require additional staff training and operational reconfiguration. The resulting overhead depends on local conditions and is difficult to quantify in practice. We therefore treat $k$ as a design parameter and evaluate a range of menu sizes. The resulting value curve shows how much expected operating cost can be reduced by adding plans, allowing planners to judge whether these gains justify the additional preparation effort.

\paragraph{Second-stage plan selection.} For a feasible plan $x\in\mathcal{X}$ and scenario $\omega\in\Omega$, let $\phi(x,\omega)\geq 0$ denote the operating cost incurred by implementing $x$ under scenario $\omega$. For the analysis and computational study, we define this cost as the maximum workload assigned to any resource:
$$
\phi(x,\omega)
=
\max_{u\in\mathcal{U}}
\left\{
\sum_{v\in\mathcal{V}}
d_{v\omega}x_{uv}
\right\}.
$$

Once demand is observed, the second-stage decision selects a prepared plan with the lowest operating cost under the realized scenario. The second-stage value for menu $\mathbf{x}$ under scenario $\omega$ is
$$
Q(\mathbf{x},\omega)
:=
\min_{\ell\in\mathcal{K}}
\phi(x^\ell,\omega).
$$

We assume that realized demand affects a plan's operating cost but not its feasibility. This assumption reflects settings in which planners implement baseline configurations and accommodate residual mismatches through limited operational exceptions, such as manual overrides, overflow buffers, or overtime. Consequently, every feasible menu admits a plan-selection decision under every scenario, and the model has relatively complete recourse.

Since the menu incurs no first-stage cost, its value is determined by the expected operating cost obtained under the scenario-dependent selection rule. The resulting optimization problem is
\begin{equation}
\mathrm{OPT}(k)
:=
\min_{\mathbf{x}\in\mathcal{X}^k}
\mathbb{E}_{\omega}\!\left[Q(\mathbf{x},\omega)\right]
=
\min_{\mathbf{x}\in\mathcal{X}^k}
\sum_{\omega\in\Omega}
p_\omega Q(\mathbf{x},\omega).
\label{eq:kadapt-compact}
\end{equation}

We refer to~\eqref{eq:kadapt-compact} as the stochastic $k$-adaptable resource-allocation problem ($k$-Adapt). The menu is constructed in the first stage, while $Q(\mathbf{x},\omega)$ captures the second-stage operating cost after scenario $\omega$ is observed. For a fixed menu, this cost can be evaluated separately for each scenario, while the same menu is used across all scenarios. Although we measure operating performance using the maximum assigned workload, the framework can accommodate other scenario-separable measures, such as completion time or total operating cost.

\section{Problem Modeling}
\label{sec:problem-modeling}

This section develops optimization formulations and performance benchmarks for the $k$-Adapt problem defined in~\eqref{eq:kadapt-compact}. We first present a deterministic equivalent MIP and establish the static and fully adaptive benchmarks, whose scenario optima also strengthen the formulation. We then derive an equivalent scenario-partition representation and use it to characterize the performance implications of limiting the menu to $k$ plans.

\subsection{Direct Formulation and Benchmarks}
\label{subsec:direct-formulation}

The $k$-Adapt problem is a two-stage stochastic program with plan-based recourse. With a finite scenario set, it admits a deterministic equivalent MIP. The first-stage variables $x_{uv}^\ell$ assign demand class $v$ to resource $u$ in plan $\ell$. The second-stage binary variables $y_\omega^\ell$ select plan $\ell$ under scenario $\omega$ while $z_\omega$ captures the selected plan's maximum workload under each scenario and determines the expected operating cost in the objective. Let $D_\omega:=\sum_{v\in\mathcal{V}}d_{v\omega}$ denote the total workload under scenario $\omega$. The resulting formulation is
\begin{subequations}
\label{model:exact-MIP}
\small
\begin{align}
\min_{x,y,z}\quad
& \sum_{\omega\in\Omega}p_\omega z_\omega
\label{eq:kadapt-obj}
\\[3pt]
\text{s.t.}\quad
& x^\ell\in\mathcal{X},
&& \forall \ell\in\mathcal{K},
\label{eq:kadapt-feas}
\\[6pt]
& \sum_{\ell\in\mathcal{K}}y_\omega^\ell=1,
&& \forall \omega\in\Omega,
\label{eq:kadapt-select}
\\[6pt]
& \sum_{v\in\mathcal{V}}d_{v\omega}x_{uv}^\ell
\leq
z_\omega+D_\omega(1-y_\omega^\ell),
&& \forall u\in\mathcal{U},\
   \ell\in\mathcal{K},\
   \omega\in\Omega,
\label{eq:kadapt-link}
\\[6pt]
& y_\omega^\ell\in\{0,1\},
&& \forall \ell\in\mathcal{K},\
   \omega\in\Omega,
\label{eq:kadapt-domain-y}
\\
& z_\omega\geq0,
&& \forall \omega\in\Omega.
\label{eq:kadapt-domain-z}
\end{align}
\end{subequations}

Objective~\eqref{eq:kadapt-obj} minimizes the expected maximum workload across demand scenarios. Constraints~\eqref{eq:kadapt-feas} generate $k$ complete assignment plans, each satisfying the indivisibility and operational requirements encoded in $\mathcal{X}$. Constraints~\eqref{eq:kadapt-select} assign each scenario to one plan. Constraints~\eqref{eq:kadapt-link} ensure that $z_\omega$ captures the maximum workload induced by the selected plan under scenario $\omega$. The total workload $D_\omega$ provides a valid baseline big-$M$ coefficient that deactivates the corresponding constraints for plans not selected under scenario $\omega$.

\paragraph{Benchmark policies.}
Formulation~\eqref{model:exact-MIP} embeds two benchmark policies corresponding to the extreme choices of $k$. We use them as reference points throughout the paper.

At one extreme, $k=|\Omega|$ allows the menu to contain a scenario-optimal plan for every modeled scenario; after demand is observed, the corresponding plan can be selected. This fully adaptive policy, denoted \textit{Fully}-Adapt, decomposes across scenarios. For each $\omega\in\Omega$, the optimal scenario-specific cost is
$$
\beta_\omega
:=
\min_{x\in\mathcal{X}}\phi(x,\omega)
=
\min_{x\in\mathcal{X}}
\max_{u\in\mathcal{U}}
\sum_{v\in\mathcal{V}}d_{v\omega}x_{uv}.
$$
The fully adaptive value is the probability-weighted sum of these scenario-specific optima:
$$
\mathrm{OPT}_{\mathrm{Full}}
:=
\mathrm{OPT}(|\Omega|)
=
\sum_{\omega\in\Omega}p_\omega\beta_\omega.
$$

At the other extreme, $k=1$ restricts the menu to a single assignment plan that is used under every demand realization, making the plan-selection variables redundant. This static policy, denoted \textit{Non}-Adapt, serves all scenarios jointly and has optimal value $\mathrm{OPT}_{\mathrm{Non}}:=\mathrm{OPT}(1)$. The corresponding scenario-specific and single-plan formulations are provided in Appendix~\ref{app:benchmarks}.

Together, the static and fully adaptive benchmarks bound the performance of every intermediate menu size. Moreover, since there are no menu- or plan-dependent costs, any feasible menu remains feasible when an additional plan is allowed. Hence, $\mathrm{OPT}(k)$ is nonincreasing in $k$, and
$$
\mathrm{OPT}_{\mathrm{Full}}
\leq
\mathrm{OPT}(k)
\leq
\mathrm{OPT}_{\mathrm{Non}},
\qquad
1\leq k\leq|\Omega|.
$$

The two benchmark policies also provide a global measure of the value of adaptability.

\begin{definition}[Adaptability gap]
\label{def:adaptability-gap}
The \emph{adaptability gap} is defined as
$$
\Delta_{\mathrm{Adapt}}
:=
\mathrm{OPT}_{\mathrm{Non}}
-
\mathrm{OPT}_{\mathrm{Full}}.
$$
\end{definition}

The adaptability gap measures the maximum reduction in expected cost available over the modeled scenario set from replacing a single shared plan with scenario-specific plans. A small gap indicates that static planning performs close to full reoptimization, whereas a large gap signals substantial value from adapting plans to demand.

For an intermediate menu size $k$, the difference $\mathrm{OPT}_{\mathrm{Non}}-\mathrm{OPT}(k)$ is the portion of the adaptability gap recovered by expanding the menu from one to $k$ plans, whereas $\mathrm{OPT}(k)-\mathrm{OPT}_{\mathrm{Full}}$ is the portion left unrecovered relative to full adaptability. When $\Delta_{\mathrm{Adapt}}>0$, we summarize menu performance by the proportion of the adaptability gap it closes:
$$
\mathrm{GapClosed}(k)
:=
\frac{\mathrm{OPT}_{\mathrm{Non}}-\mathrm{OPT}(k)}
     {\Delta_{\mathrm{Adapt}}}.
$$
By construction, $0\leq\mathrm{GapClosed}(k)\leq1$; larger values indicate that the menu captures more of the value available under full adaptability. Examining $\mathrm{GapClosed}(k)$ across values of $k$ shows how quickly this value accrues as the menu expands and helps planners weigh the resulting gains against preparation, training, and reconfiguration costs not included in the model.

\paragraph{Formulation strengthening.}
The scenario-optimal values $\beta_\omega$ obtained from \textit{Fully}-Adapt can also be used to strengthen formulation~\eqref{model:exact-MIP}. For the maximum-workload objective considered here, $D_\omega$ bounds the workload assigned to any resource, and the scenario-specific values allow the baseline big-$M$ coefficient $D_\omega$ to be reduced as follows.

\begin{proposition}
\label{prop:strengthened-linking}
For every $\omega\in\Omega$, the inequality $z_\omega\geq\beta_\omega$ is valid. Moreover, constraints~\eqref{eq:kadapt-link} can be strengthened to

$$
\sum_{v\in\mathcal{V}}d_{v\omega}x_{uv}^\ell
\leq
z_\omega+(D_\omega-\beta_\omega)(1-y_\omega^\ell),
\qquad
\forall u\in\mathcal{U},\ \ell\in\mathcal{K},\ \omega\in\Omega.
$$

Adding these lower bounds and replacing constraints~\eqref{eq:kadapt-link} with the strengthened constraints preserves the integer feasible set.
\end{proposition}

\begin{proof}
Consider any integer-feasible solution and fix $\omega\in\Omega$. The plan selected under scenario $\omega$ belongs to $\mathcal{X}$, so the active linking constraints imply that $z_\omega$ is at least its maximum resource workload, which is at least $\beta_\omega$ by definition; hence, $z_\omega\geq\beta_\omega$. If $y_\omega^\ell=1$, the strengthened constraint coincides with the original selected-plan constraint. If $y_\omega^\ell=0$, then $\sum_{v\in\mathcal{V}}d_{v\omega}x_{uv}^\ell\leq D_\omega\leq z_\omega+D_\omega-\beta_\omega$, where the second inequality follows from $z_\omega\geq\beta_\omega$. Thus, no integer-feasible solution is excluded. Finally, since $0\leq\beta_\omega\leq D_\omega$, the strengthened coefficient $D_\omega-\beta_\omega$ is nonnegative and no larger than the baseline coefficient $D_\omega$. Hence, each strengthened constraint dominates its original counterpart, and the integer feasible set is unchanged.
\end{proof}

The \textit{Fully}-Adapt benchmark thus serves both as a performance reference and as a source of formulation-strengthening parameters. Computing the benchmark produces $\beta_\omega$ for every scenario, allowing these values to be reused in the strengthened formulation without additional scenario-level solves. We use the strengthened formulation throughout the computational study; Section~\ref{sec:case-comp} reports its effects on certified bounds and incumbent solutions.

\subsection{Partition Reformulation}
\label{subsec:structure}

Formulation~\eqref{model:exact-MIP} designs the menu from the plan perspective: it constructs $k$ plans and assigns each scenario to one of them. An equivalent perspective focuses on the induced partition of scenarios. The scenario assignments partition $\Omega$ into at most $k$ subsets, or \emph{scenario groups}, with all scenarios in a group sharing a common plan. Conversely, any partition of $\Omega$ into at most $k$ groups, together with a feasible plan for each group, defines a feasible policy. Whenever $|\Omega|>k$, at least one group contains multiple scenarios. This partition view is established in the stochastic $k$-adaptability literature \citep{buchheim2019k,malaguti2022k}. We use it to quantify the cost of sharing plans across scenarios and to guide the design of scalable heuristics in Section~\ref{sec:approaches}.

\paragraph{Set-partitioning formulation.}
Recall that $\phi(x,\omega)$ denotes the maximum workload induced by plan $x\in\mathcal{X}$ under scenario $\omega\in\Omega$. For any nonempty subset $S\subseteq\Omega$, define the optimal cost of serving all scenarios in $S$ with one common plan as
\begin{equation*}
c(S)
:=
\min_{x\in \mathcal{X}}
\sum_{\omega\in S}
p_\omega \phi(x,\omega).
\label{eq:cluster-cost}
\end{equation*}

Let $\mathcal{S}$ denote the family of nonempty subsets of $\Omega$. For each $S\in\mathcal{S}$, define a binary variable $z_S$ that equals one if $S$ is selected as a scenario group and zero otherwise. Using the subset costs $c(S)$, consider the following set-partitioning formulation:
\begin{subequations}
\label{model:partition-IP}
\begin{align}
\min_{z}\quad
& \sum_{S\in\mathcal{S}} c(S)z_S
\label{eq:partition-IP-obj}
\\
\text{s.t.}\quad
& \sum_{S\in\mathcal{S}:\,\omega\in S} z_S = 1,
&& \forall \omega\in\Omega,
\label{eq:partition-IP-assign}
\\
& \sum_{S\in\mathcal{S}} z_S \leq k,
\label{eq:partition-IP-k}
\\
& z_S\in\{0,1\},
&& \forall S\in\mathcal{S}.
\label{eq:partition-IP-dom}
\end{align}
\end{subequations}

Each selected subset $S$ represents a group of scenarios served by one common plan, at cost $c(S)$. Constraints~\eqref{eq:partition-IP-assign} require the selected subsets to partition $\Omega$, while constraint~\eqref{eq:partition-IP-k} limits the number of common plans used to at most $k$; the menu may use fewer plans when additional plans provide no further improvement. The formulation therefore represents the same menu-design problem as formulation~\eqref{model:exact-MIP}, but in terms of scenario groups rather than individual plans.

Although equivalent, the set-partitioning formulation is impractical to construct explicitly. It contains $2^{|\Omega|}-1$ potential scenario groups, and computing each coefficient $c(S)$ requires solving an NP-hard, scenario-restricted instance of the \textit{Non}-Adapt model~\eqref{model:non-adapt}. Nevertheless, the formulation provides a useful analytical view of how the cost of limited adaptability is distributed across scenario groups. To quantify the cost imposed when a group of scenarios must share a common plan, we introduce the following local measure.

\begin{definition}[Pooling loss]
\label{def:pooling-loss}
For any nonempty subset $S\subseteq\Omega$, the \emph{pooling loss} is
$$
L(S)
:=
c(S)
-
\sum_{\omega\in S}p_\omega\beta_\omega.
$$
\end{definition}

The pooling loss $L(S)$ measures the additional expected operating cost of serving all scenarios in $S$ with a common plan instead of optimizing a separate plan for each scenario. It satisfies $L(S)\geq0$ and equals zero precisely when the scenarios in $S$ share a common optimal plan. In particular, $L(\{\omega\})=0$ for every $\omega\in\Omega$, whereas $L(\Omega)=\Delta_{\mathrm{Adapt}}$.

Let $\mathcal{P}_k^\star$ denote an optimal partition for menu size $k$. Since its groups partition $\Omega$, their pooling losses satisfy
$$
\mathrm{OPT}(k)-\mathrm{OPT}_{\mathrm{Full}}
=
\sum_{S\in\mathcal{P}_k^\star}L(S).
$$
Thus, the residual cost relative to full adaptability is exactly the sum of the pooling losses of the selected scenario groups. This decomposition identifies how much each group contributes to the residual cost and provides the basis for the heuristic methods developed in Section~\ref{sec:approaches}.

\section{Solution Approaches}
\label{sec:approaches}

We next turn to solution approaches for the $k$-Adapt problem, which is NP-hard even for $k=1$. For $k>1$, the effectiveness of each plan depends on which scenarios select it, while those selections depend on the other plans available in the menu. This interdependence between plan design and scenario assignment creates a large combinatorial search space.

To address this computational challenge, we consider three approaches that differ in how they search over feasible menus. \textsc{MIP-TL} optimizes the plans and their scenario assignments jointly through the direct formulation~\eqref{model:exact-MIP}. \textsc{CG-Heuristic} applies column generation to the partition formulation~\eqref{model:partition-IP}, dynamically generating promising scenario groups.  \textsc{SR-Heuristic} follows a more restricted constructive search, using pooling loss to prioritize groups within a greedy sequential-refinement procedure.

\subsection{Direct MIP Optimization}

We solve the strengthened formulation~\eqref{model:exact-MIP} directly using an off-the-shelf commercial MIP solver subject to a prescribed time limit. We refer to this approach as \textsc{MIP-TL} and use it throughout the computational study. When optimality is certified within the time limit, \textsc{MIP-TL} provides an exact solution; otherwise, its incumbent solution and valid lower bound provide reference points for evaluating the heuristic approaches that we discuss next.

\subsection{Column Generation Heuristic}

We develop a column-generation heuristic for the partition reformulation~\eqref{model:partition-IP} to avoid explicitly enumerating all scenario groups. The heuristic alternates between solving a restricted master LP and pricing new columns, each representing a scenario group served by a common plan. The generated plans are stored in a library $\mathcal{L}$, from which a final IP selects a menu of at most $k$ plans. Standard pricing identifies improving columns individually but does not coordinate their scenario memberships. We therefore introduce \emph{menu-induced template pricing}, which uses the partition induced by a menu recovered from the current library to coordinate targeted searches for improving columns across its scenario groups.

\paragraph{Restricted master and standard pricing.}

The LP phase uses an equivalent set-covering form of~\eqref{model:partition-IP}, obtained by replacing the assignment equalities~\eqref{eq:partition-IP-assign} with coverage inequalities; any excess coverage can be removed without increasing cost.

Given a restricted family $\mathcal{S}'\subseteq\mathcal{S}$, the restricted master problem (RMP) is the restriction of this LP to the columns indexed by $\mathcal{S}'$ and is re-solved as new columns are added. Let $\rho_\omega\geq0$ and $\mu\leq0$ denote the dual multipliers associated with the coverage and cardinality constraints, respectively. A column indexed by $S$ has reduced cost $c(S)-\sum_{\omega\in S}\rho_\omega-\mu$. Substituting the definition of $c(S)$ and minimizing over all nonempty scenario groups yields the pricing problem
\begin{equation}
\label{model:pricing}
\min_{\substack{x\in\mathcal{X}\\\emptyset\ne S\subseteq\Omega}}
\left\{
-\mu+
\sum_{\omega\in S}
\left[p_\omega\phi(x,\omega)-\rho_\omega\right]
\right\}.
\end{equation}

The pricing problem is a prize-collecting variant of \textit{Non}-Adapt: it jointly selects a common plan and a scenario group by balancing the cost of serving the included scenarios against their dual rewards. If an optimal solution $(x^\star,S^\star)$ has negative reduced cost, the column indexed by $S^\star$ is added to $\mathcal{S}'$, and its associated plan $x^\star$ is retained in $\mathcal{L}$.

\paragraph{Menu-induced template pricing.}
Standard pricing searches for columns with negative reduced cost but does not account for how those columns work together in a $k$-plan menu. To incorporate this joint structure, we introduce \emph{menu-induced template pricing}. An auxiliary IP selects the minimum-cost menu supported by the current plan library $\mathcal{L}$ and assigns every scenario to a selected plan. The resulting groups serve as \textit{templates} for targeted pricing searches, coordinating the generation of improving columns around a common scenario partition.

Building on related methods for coordinating pricing searches~\citep{ghoniem2009complementary,elhallaoui2005dynamic,benchimol2012stabilized}, we extend the template-pricing framework of~\citet{marshall2026template} to $k$-plan menu design by inducing templates from a feasible integer menu. Marshall et al. leverage the predefined column families of a Dantzig--Wolfe reformulation to construct templates directly from the current RMP solution. An analogous construction in our setting would require $k$ interchangeable, plan-indexed column families, creating symmetry and multiple equivalent representations of the same menu. We instead use the assignment groups produced by an auxiliary IP over $\mathcal{L}$ as templates. With the candidate plans fixed, this IP involves only menu-selection and scenario-assignment decisions and can be embedded efficiently in the column-generation procedure. Since its assignment groups form a feasible scenario partition, they coordinate the targeted pricing searches around the structure of a $k$-plan menu.

\begin{figure}[ht!]
\centering
\resizebox{\linewidth}{!}{%
\begin{tikzpicture}[
    font=\scriptsize,
    block/.style={
        draw,
        rounded corners=1.5pt,
        align=center,
        text width=2.45cm,
        minimum height=12mm,
        inner sep=2.5pt
    },
    pool/.style={
        block,
        text width=2.25cm
    },
    added/.style={
        block,
        fill=black!7
    },
    update/.style={
        block,
        text width=1.90cm
    },
    terminal/.style={
        block,
        text width=2.65cm,
        fill=black!3
    },
    flow/.style={
        -{Stealth[length=1.8mm]},
        line width=0.55pt
    },
    support/.style={
        -{Stealth[length=1.8mm]},
        line width=0.55pt,
        dashed
    },
    edgelabel/.style={
        font=\tiny,
        align=center,
        fill=white,
        inner sep=1pt
    }
]

\node[pool] (pools)
{\textbf{Restricted columns} $\mathcal S'$\\
\textbf{Plan library} $\mathcal L$};

\node[block, right=10mm of pools] (rmp)
{\textbf{Solve RMP}\\
LP over $\mathcal S'$};

\node[block, right=11mm of rmp] (standard)
{\textbf{Standard pricing}\\
reduced-cost search};

\node[update, right=13mm of standard] (update)
{\textbf{Update}\\
$\mathcal S'$ and $\mathcal L$};

\draw[flow] (pools) -- (rmp);
\draw[flow] (rmp) --
    node[edgelabel,above] {duals}
    (standard);
\draw[flow] (standard) -- (update);

\node[added, below=14mm of rmp] (menu)
{\textbf{Menu-recovery IP}\\
plan--scenario templates};

\node[added, below=14mm of standard] (template)
{\textbf{Template pricing}\\
$\leq k$ parallel\\
lexicographic solves};

\draw[support]
    (pools.south) |-
    node[edgelabel,pos=0.72,above] {$\mathcal L$}
    (menu.west);

\draw[flow] (menu) -- (template);

\draw[support] (standard.south) --
    node[edgelabel,right=1pt,align=left]
    {improvement\\threshold}
    (template.north);

\draw[flow] (template.east) -| (update.south);

\node[
    draw,
    dashed,
    rounded corners=2pt,
    inner sep=3mm,
    fit=(menu)(template)
] (templatebox) {};

\node[font=\scriptsize\bfseries,anchor=south west]
    at (templatebox.north west)
    {Menu-induced template pricing};

\path (update.north) ++(0,5mm) coordinate (looptopright);
\path (pools.north) ++(0,5mm) coordinate (looptopleft);

\draw[flow]
    (update.north) --
    (looptopright) --
    node[edgelabel,above]
    {updated $\mathcal S'$ and $\mathcal L$}
    (looptopleft) --
    (pools.north);

%
%
%
%


\node[terminal, right=16mm of update] (finalmenu)
{\textbf{Final menu selection}\\
IP over final $\mathcal L$};

\draw[flow] (update.east) --
    node[edgelabel,above] {at termination}
    (finalmenu.west);

\end{tikzpicture}%
}
\caption{Workflow of \textsc{CG-Heuristic} with menu-induced template pricing.}
\label{fig:cg-workflow}
\end{figure}
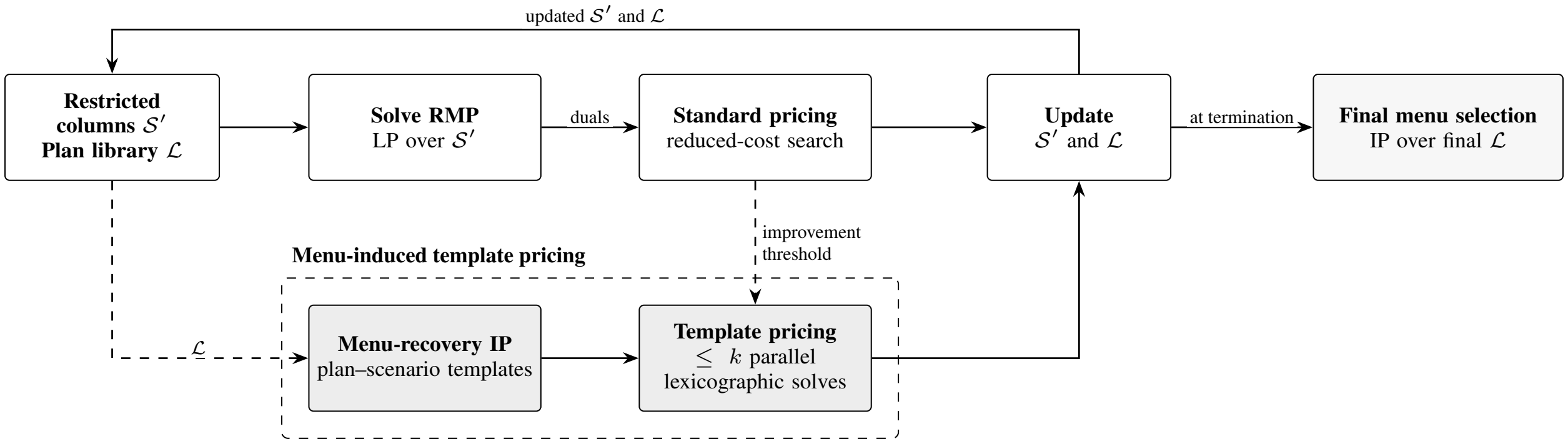

Figure~\ref{fig:cg-workflow} summarizes the procedure. At each iteration, standard pricing is solved first, and its reduced-cost improvement sets the reference for the targeted searches. The menu-recovery IP selects a menu from the current library $\mathcal{L}$ and assigns each scenario to a selected plan. The resulting scenario groups define at most $k$ templates for targeted pricing. For each template, targeted pricing solves a lexicographic problem. The first stage maximizes agreement between the candidate scenario group and the template, subject to achieving a prescribed fraction of the standard-pricing reduced-cost improvement. The second stage minimizes reduced cost among the plan--group pairs attaining maximum agreement. Together, standard and targeted pricing generate at most $k+1$ candidate plans per iteration. Each candidate is retained in $\mathcal{L}$ and paired with the scenario group that minimizes its reduced cost. Any resulting plan--group column with negative reduced cost is added to the RMP.

At termination, the best valid lower bound obtained during column generation is retained. A final menu-selection IP then selects the best feasible menu supported by the final plan library $\mathcal{L}$. Algorithm~\ref{alg:CG} in Appendix~\ref{app:cg-heuristic} provides the complete procedure.

\subsection{Sequential Refinement Heuristic}
\label{sec:sequential-refinement}

Whereas \textsc{CG-Heuristic} searches broadly over a growing collection of scenario groups, the proposed sequential refinement heuristic (\textsc{SR-Heuristic}) constructs the menu incrementally, using pooling loss relative to \textit{Fully}-Adapt to identify which scenario group to refine next.

\paragraph{Sequential construction.}
The heuristic starts by solving $2$-Adapt over the full scenario set $\Omega$ to obtain two plans and their induced scenario groups. At each subsequent iteration, it solves $2$-Adapt over the group identified by the refinement criterion defined below. The two resulting plans replace the plan serving that group, while all other plans are retained. Each refinement therefore increases the menu size by one.

All scenarios are then reassigned to their least-cost plans in the expanded menu, allowing the two new plans to serve scenarios outside the group selected for refinement. Both are subsequently refitted by solving a \textit{Non}-Adapt problem over their updated scenario groups. Repeating this process produces successively larger menus until the target menu size is reached.

\paragraph{Refinement criterion.}
Consider a current $j$-plan menu $\mathbf{x}=(x^1,\ldots,x^j)$. Assign each scenario to its least-cost plan, with ties broken consistently. For each plan index $\ell\in\{1,\ldots,j\}$, let $S_\ell\subseteq\Omega$ denote the group of scenarios assigned to $x^\ell$. Since these groups partition $\Omega$, the current menu's gap from \textit{Fully}-Adapt is
$$
\sum_{\ell=1}^j
\sum_{\omega\in S_\ell}
p_\omega\phi(x^\ell,\omega)
-
\mathrm{OPT}_{\mathrm{Full}}
=
\sum_{\ell=1}^j
\sum_{\omega\in S_\ell}
p_\omega\bigl(\phi(x^\ell,\omega)-\beta_\omega\bigr).
$$
The inner sum on the right, denoted $\widehat L_\ell$, is the excess cost from serving the scenarios in $S_\ell$ with the common plan $x^\ell$, relative to allowing each scenario its \textit{Fully}-Adapt plan; it is an upper bound on the pooling loss $L(S_\ell)$ and equals it when $x^\ell$ is optimal for $S_\ell$. The heuristic next selects and refines the non-singleton group with the largest positive value of $\widehat L_\ell$, indexed by
$$
\ell^\star
\in
\arg\max_{\substack{\ell\in\{1,\ldots,j\}\\ |S_\ell|\geq 2}}
\sum_{\omega\in S_\ell}
p_\omega\bigl(\phi(x^\ell,\omega)-\beta_\omega\bigr).
$$

Overall, \textsc{SR-Heuristic} traces a single refinement path through the menu space. Successive menus have a weakly nested plan structure: each retains every plan from its predecessor except the one selected for refinement, which is replaced by two new plans. Their induced scenario partitions, however, need not be nested, as global reassignment may move scenarios across the expanded menu. An update is accepted only if it preserves or improves the expected operating cost; the resulting cost sequence is therefore nonincreasing. Algorithm~\ref{alg:SR} in Appendix~\ref{app:sr-heuristic} provides the complete procedure.

\section{Case Study}
\label{sec:case-study}

We apply the framework to sort planning at a major parcel carrier. The case study evaluates the computational performance of the proposed solution methods, quantifies the operational value of $k$-plan flexibility, and examines the managerial implications for menu design and its deployment.

\subsection{Experimental Setup}
\label{sec:case-setup}

We consider a parcel sort hub in which packages arriving in inbound trailers first pass through a primary conveyor sorter and are then routed to parallel secondary sorters, where they are sorted onto outbound trucks for shipping.  A demand class comprises parcels with the same destination and service class; for example, overnight parcels bound for Atlanta form one demand class, while ground-service parcels bound for Chicago form another. Let $\mathcal{V}$ denote the set of demand classes and $\mathcal{U}$ the set of secondary sorters. Each demand class is assigned to exactly one sorter, and each sorter handles at most $n$ demand classes. The feasible set for a single plan is therefore

$$
\mathcal{X}
:=
\left\{
x\in\{0,1\}^{|\mathcal{U}||\mathcal{V}|}:
\sum_{u\in\mathcal{U}}x_{uv}=1
\quad \forall v\in\mathcal{V},
\quad
\sum_{v\in\mathcal{V}}x_{uv}\leq n
\quad \forall u\in\mathcal{U}
\right\}.
$$

With the secondary sorters operating in parallel, the maximum sorter workload determines the secondary-sort completion time. At the carrier's manual sorting rate of $800$ packages per hour, a difference of $200$ parcels in this workload corresponds to approximately $15$ minutes of sort time.

\paragraph{Test instances.}
The study uses $15$ instances derived from the carrier's operational data, summarized in Table~\ref{table:test_instances}. Each instance represents a recurring $(\text{hub},\text{work shift})$ pair, such as a Monday morning sort at a Chicago hub, and contains between $30$ and $318$ demand classes. For each instance, we use $|\Omega|=20$ demand scenarios reflecting the class-level package-volume variation observed in the carrier's historical records. We assign each scenario equal probability $p_\omega=1/|\Omega|$ and use this scenario set to design the plan menus. For operational context, each hub--shift pair recurs weekly, so $20$ scenarios correspond in number to roughly four to five months of weekly shift realizations and span several plan-refresh cycles, as plans are typically refreshed every few weeks. Settings with broader demand variation may warrant larger scenario sets, trading broader demand coverage against additional computational effort.

\begin{table}[ht!]
\centering
\caption{Group-level summary of the 15 test instances. Each group contains
three instances.}
\label{table:test_instances}
\small
\setlength{\tabcolsep}{11pt}
\renewcommand{\arraystretch}{1.15}
\begin{tabular}{@{}ccccc@{}}
\toprule
\textbf{Group} &
\shortstack{\textbf{Sorters}\\$\boldsymbol{|\mathcal U|}$} &
\shortstack{\textbf{Sorter capacity}\\$\boldsymbol{n}$} &
\shortstack{\textbf{Demand classes}\\$\boldsymbol{|\mathcal V|}$} &
\shortstack{\textbf{Average total demand}\\\textbf{(parcels)}} \\
\midrule
1 &  8 &  8 & $30,\;45,\;60$    & $27{,}490$ \\
2 &  6 & 12 & $50,\;62,\;71$    & $31{,}650$ \\
3 &  9 & 14 & $96,\;105,\;125$  & $37{,}430$ \\
4 & 12 & 22 & $175,\;190,\;240$ & $41{,}960$ \\
5 & 10 & 37 & $222,\;285,\;318$ & $43{,}260$ \\
\bottomrule
\end{tabular}
\end{table}

The main analysis evaluates each menu on its design scenarios and therefore measures the modeled value of $k$-plan flexibility. We also hold each resulting menu fixed and evaluate it, without reoptimization, on a separate set of demand realizations. These additional realizations are excluded from menu optimization, allowing us to assess whether the savings persist beyond the original design scenarios.

\paragraph{Implementation.}
For each instance, we evaluate menu sizes $k=2,\ldots,10$ using the three approaches in Section~\ref{sec:approaches}: \textsc{MIP-TL}, the time-limited strengthened direct formulation; \textsc{CG-Heuristic}, the column-generation method over the partition reformulation; and \textsc{SR-Heuristic}, the pooling-loss-guided refinement heuristic. \textsc{MIP-TL} and \textsc{CG-Heuristic} solve each menu size independently, whereas \textsc{SR-Heuristic} follows a single trajectory, starting with $2$-Adapt over the full scenario set and adding one plan at a time through $k=10$.

All experiments are run on a university high-performance computing cluster using AMD EPYC processors and Gurobi~10.0.1. Solver settings are fixed by subproblem type and applied consistently throughout the test bed. The time budgets keep the three approaches within a comparable offline computational window while accommodating their different solution procedures. \textsc{MIP-TL} is given a two-hour limit per $(\text{instance},k)$ cell; \textsc{CG-Heuristic} uses a two-hour budget for its main column-generation loop, together with fixed limits for initialization and pricing; and \textsc{SR-Heuristic} uses fixed limits for its initial two-plan solve, subsequent splits, and refits. Detailed settings are reported in Appendix~\ref{app:solver-settings}.

\subsection{Computational Performance}
\label{sec:case-comp}

We first evaluate the computational requirements of the two benchmark policies and then compare the runtime and solution quality of the three approaches for constructing $k$-plan menus. Runtimes are reported as observed under the time limits of Appendix~\ref{app:solver-settings}.

\paragraph{Benchmark policies.}
We first solve the two reference policies that bound the performance of any $k$-plan menu: the static \textit{Non}-Adapt policy and the scenario-wise \textit{Fully}-Adapt policy. \textit{Fully}-Adapt decomposes into independent scenario subproblems, all of which are solved to a relative optimality tolerance of $10^{-3}$. \textit{Non}-Adapt instead couples all scenarios in a single mixed-integer program; it reaches the two-hour limit on $8$ of the $15$ instances, with final MIP gaps below $0.3\%$ in every case. For these eight instances, all reported quantities involving \textit{Non}-Adapt use the best incumbent obtained at the time limit. Table~\ref{tab:benchmarks} reports the per-instance runtime of \textit{Non}-Adapt and the per-scenario runtime of \textit{Fully}-Adapt by instance group.

\begin{table}[ht!]
\centering
\caption{Average runtime (seconds) of the reference policies by instance group.}
\label{tab:benchmarks}
\small
\begin{tabular}{lcc}
\toprule
\textbf{Instances}
& \textit{Non}-Adapt
& \textit{Fully}-Adapt \\
& \textbf{(per instance)}
& \textbf{(per scenario)} \\
\midrule
Group 1 & $4{,}458$ & $57.5$ \\
Group 2 & $241$     & $1.4$ \\
Group 3 & $7{,}200$ & $4.7$ \\
Group 4 & $7{,}200$ & $4.1$ \\
Group 5 & $4{,}585$ & $0.7$ \\
\midrule
\textbf{Average} & $\mathbf{4{,}737}$ & $\mathbf{13.7}$ \\
\bottomrule
\end{tabular}
\end{table}

These runtimes show that computing a scenario-specific plan is generally fast; the practical limitation of \textit{Fully}-Adapt lies instead in implementing a potentially different configuration after demand is observed, as discussed in Section~\ref{sec:case-operational}.

\paragraph{Menu-construction runtime.}
\textsc{MIP-TL} and \textsc{CG-Heuristic} solve each menu size independently. The strengthened \textsc{MIP-TL} formulation reaches the two-hour limit on every run. \textsc{CG-Heuristic} requires a median of $69$ minutes for one specified menu size. Its median runtime is highest at $k=3$, at $106$ minutes, and decreases to approximately $60$ minutes for $k=8$--$10$. In contrast, a single \textsc{SR-Heuristic} run generates all nine menus from $k=2$ through $k=10$ in a median of $69$ minutes, with the $k=2$ menu available in a median of $14$ minutes.

\paragraph{Solution quality.}
None of the methods proves optimality within the allocated budget. We therefore assess solution quality relative to the strongest of three valid lower bounds available for each instance and menu size: the \textit{Fully}-Adapt value, the best branch-and-bound bound obtained by the strengthened \textsc{MIP-TL}, and the dual bound produced by \textsc{CG-Heuristic}. Table~\ref{tab:opt-gaps} reports the mean relative optimality gaps with respect to this common bound. Appendix~\ref{app:bound-comparison} compares the tightness of the three lower bounds.

\begin{table}[ht!]
\centering
\caption{Mean optimality gap (\%) of each method by menu size $k$, averaged across the $15$ test instances, where the gap is $(v-\underline{v})/v$ for method objective value $v$ and best valid lower bound $\underline{v}$.}
\label{tab:opt-gaps}
\small
\begin{tabular}{cccc}
\toprule
$k$ & \textsc{MIP-TL} & \textsc{CG-Heuristic} & \textsc{SR-Heuristic} \\
\midrule
 2 & 3.26 & 2.77 & \textbf{2.52} \\
 3 & 3.15 & 2.85 & \textbf{2.76} \\
 4 & 2.40 & \textbf{1.96} & 1.97 \\
 5 & 1.97 & 1.51 & \textbf{1.49} \\
 6 & 1.54 & \textbf{1.07} & 1.14 \\
 7 & 1.31 & \textbf{0.77} & 0.79 \\
 8 & 1.24 & \textbf{0.50} & 0.53 \\
 9 & 0.91 & \textbf{0.30} & 0.36 \\
10 & 1.03 & \textbf{0.21} & 0.25 \\
\midrule
\textbf{Mean} & 1.87 & 1.33 & \textbf{1.31} \\
\bottomrule
\end{tabular}
\end{table}

Neither heuristic dominates across menu sizes, and their overall mean gaps remain close. Both attain smaller mean gaps than \textsc{MIP-TL} at every menu size. In particular, \textsc{CG-Heuristic} produces better solutions than \textsc{MIP-TL} in $91\%$ of the test cases, with a median runtime of $69$ minutes, whereas \textsc{MIP-TL} reaches the $120$-minute limit on every run. Thus, \textsc{CG-Heuristic} improves on the time-limited MIP benchmark in both average solution quality and runtime. \textsc{SR-Heuristic} provides a further computational advantage when evaluating multiple menu sizes: it produces the complete menu sequence in approximately the time required for one \textsc{CG-Heuristic} run while yielding menus of similar quality.

\paragraph{Effect of formulation strengthening.}
We compare the original and strengthened \textsc{MIP-TL} formulations under the same two-hour limit. Across the $135$ instance--menu-size combinations, the strengthening reduces the incumbent values by only $0.2\%$ on average, while the mean relative gap decreases from around $40\%$ to $2.0\%$. Appendix~\ref{app:mip-strengthening} reports the detailed results.

In the operational analysis that follows, we report results for menus constructed by \textsc{CG-Heuristic}, which produced the lowest-cost menus on most of the tested instance--menu-size combinations. Menus produced by \textsc{MIP-TL} and \textsc{SR-Heuristic} exhibit similar operational patterns. Section~\ref{sec:case-managerial} returns to the practical choice among the three methods.

\subsection{Operational Value of $k$-Plan Flexibility}
\label{sec:case-operational}

We quantify the operational value of full adaptability and examine how much of it can be captured by a small menu of plans prepared in advance.

\paragraph{Full adaptability.}
Across the $15$ instances, moving from a single fixed plan under \textit{Non}-Adapt to scenario-specific assignments under \textit{Fully}-Adapt reduces the expected workload on the busiest sorter by an average of $360$ parcels, or approximately $8\%$. At the carrier's processing rate, this adaptability gap corresponds to $27$ minutes of sort time and can provide additional buffer before scheduled outbound departures. The gap ranges from approximately $21$ to $37$ minutes across instances; Section~\ref{sec:case-managerial} examines the source of this variation.

\begin{figure}[ht!]
\centering
\begin{subfigure}[t]{0.46\textwidth}
\centering
\includegraphics[width=\linewidth]{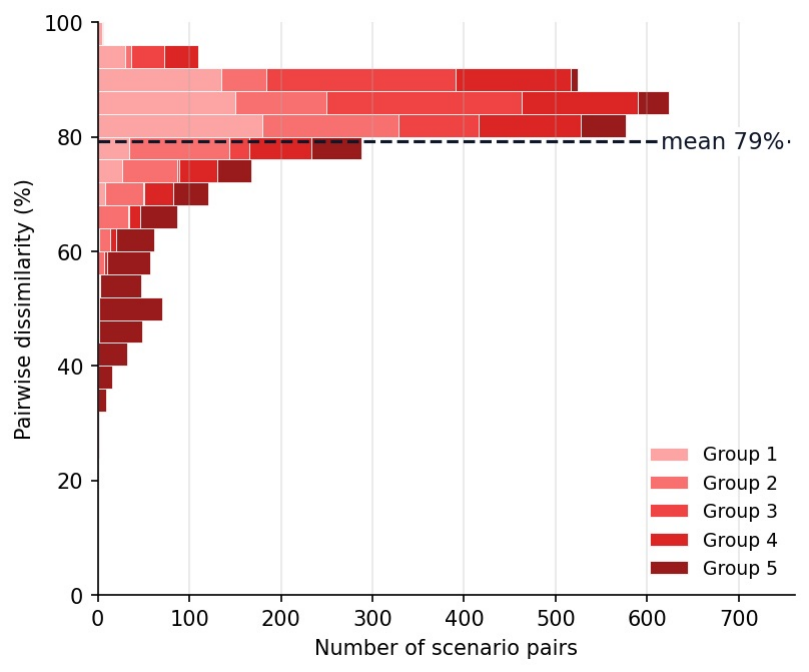}
\caption{Assignment dissimilarity (Hamming distance).}
\label{fig:fa-hamming}
\end{subfigure}
\hfill
\begin{subfigure}[t]{0.46\textwidth}
\centering
\includegraphics[width=\linewidth]{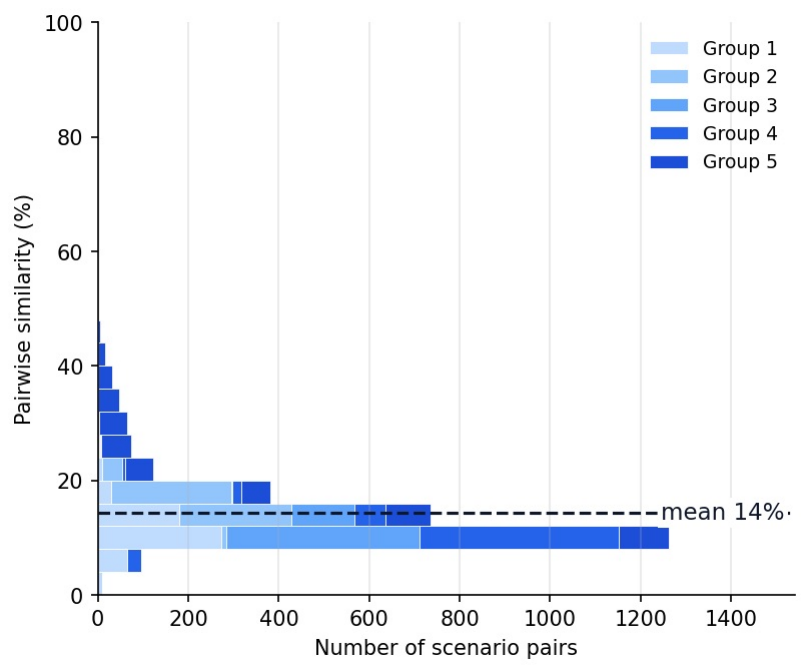}
\caption{Grouping similarity (co-assignment overlap).}
\label{fig:fa-overlap}
\end{subfigure}
\caption{Pairwise differences among \textit{Fully}-Adapt plans. The distributions summarize $2{,}850$ plan comparisons ($190$ per instance), grouped by instance group. Dashed lines indicate cross-instance means.}
\label{fig:fa-instability}
\end{figure}

The practical value of \textit{Fully}-Adapt depends on how effectively its scenario-specific plans can be implemented. Figure~\ref{fig:fa-instability} characterizes one source of the implementation burden by comparing these plans using two pairwise measures. For each pair of scenario-specific plans within an instance, \textit{assignment dissimilarity} is measured by Hamming distance, the fraction of demand classes assigned to different sorters in the two plans being compared, whereas \textit{grouping similarity} is measured by pairwise co-assignment, the fraction of demand-class pairs grouped together in both plans regardless of sorter identity. Using the scenario-specific optimal solutions returned by the solver, the cross-instance averages of these measures are $79\%$ and $14\%$, respectively.

Note that scenario-specific optima may be nonunique, so these comparisons do not measure the minimum plan variation required to attain the \textit{Fully}-Adapt benchmark. They nevertheless illustrate the potentially substantial implementation burden associated with independently optimized scenario-specific configurations. Attaining the benchmark in practice could require either supporting a large set of materially different sorter configurations or constructing and implementing a new configuration after demand is observed. A $k$-plan menu instead limits the supported set to at most $k$ configurations while retaining responsiveness to observed demand. These configurations can be programmed and validated in advance, and the workforce can be trained accordingly.

\begin{figure}[ht!]
\centering
\begin{subfigure}[t]{0.47\textwidth}
\centering
\includegraphics[width=\linewidth]{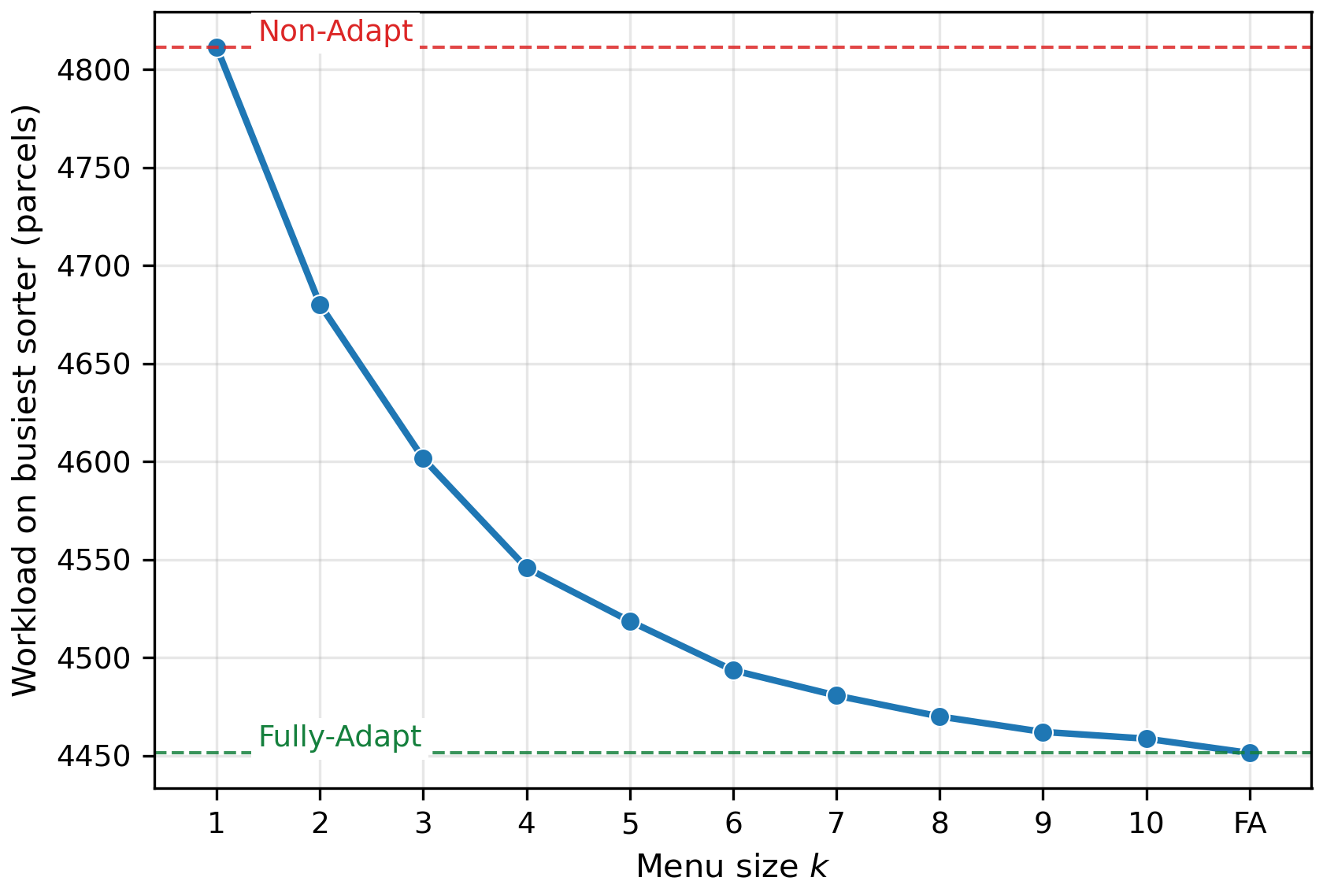}
\caption{Expected maximum sorter workload.}
\label{fig:op-workload}
\end{subfigure}
\hfill
\begin{subfigure}[t]{0.51\textwidth}
\centering
\includegraphics[width=\linewidth]{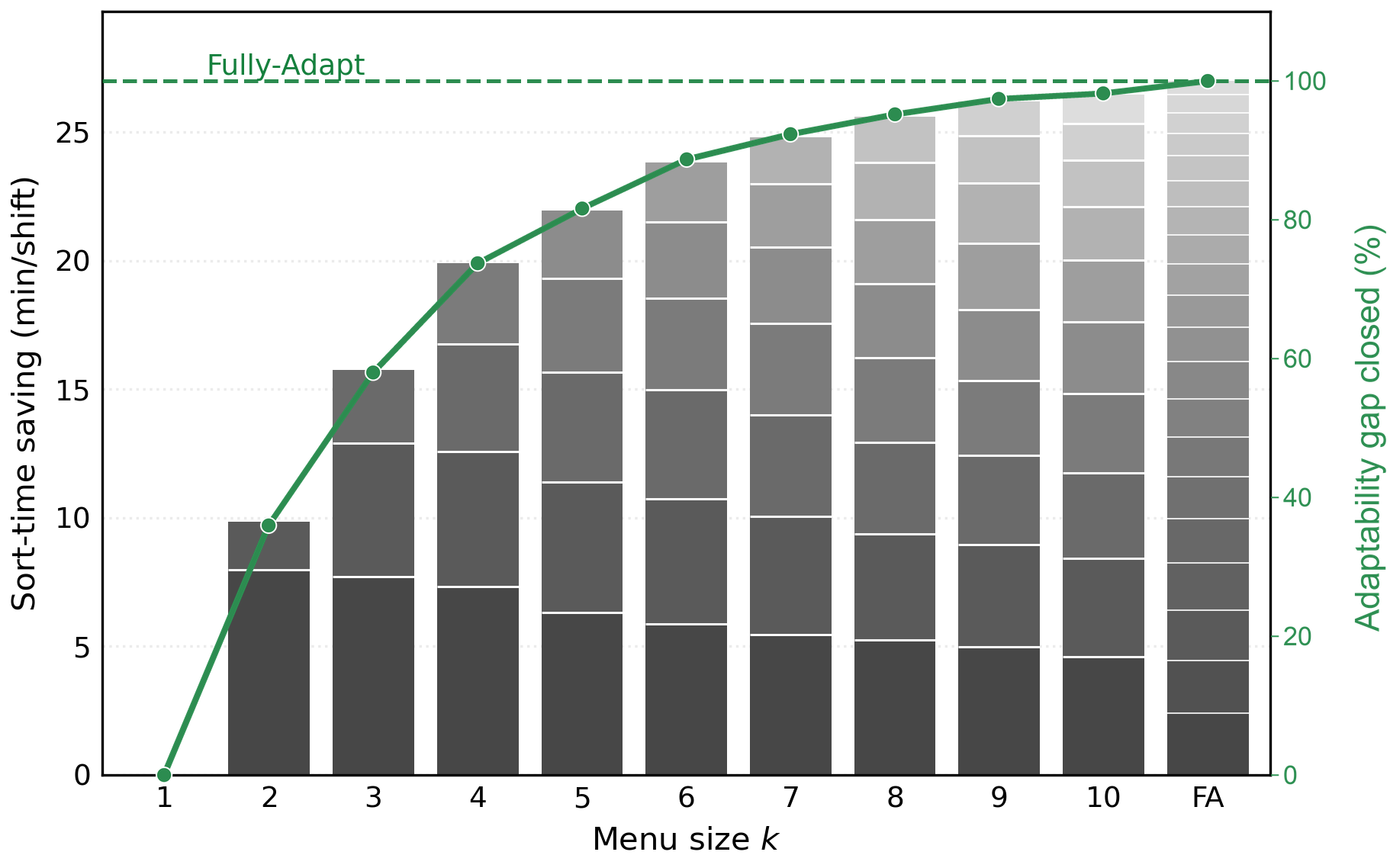}
\caption{Time-equivalent workload reduction and gap recovery.}
\label{fig:op-sorttime}
\end{subfigure}
\caption{Average operational performance of \textsc{SR-Heuristic} menus across the $15$ test instances. The left plot reports the expected maximum sorter workload; the right plot reports time-equivalent workload reductions relative to \textit{Non}-Adapt on the left axis, and the mean share of the adaptability gap recovered on the right axis.}
\label{fig:menu-performance}
\end{figure}

\paragraph{Menu performance.}
Figure~\ref{fig:menu-performance} reports how much of this value menus recover. Relative to \textit{Non}-Adapt, two-, four-, and six-plan menus reduce the expected maximum workload by amounts equivalent to approximately $10$, $20$, and $24$ minutes, respectively; averaged across the instances, a three-plan menu recovers about $58\%$ of the adaptability gap and a six-plan menu almost $90\%$. A six-plan menu thus captures $24$ of the $27$ time-equivalent minutes available under \textit{Fully}-Adapt.
Beyond six plans, each additional plan reduces the expected maximum workload by the equivalent of less than one minute on average on the design scenarios. Thus, in this setting, a small menu captures most of the value of full adaptability.

\subsection{Practical Considerations}
\label{sec:case-managerial}

We next turn to the design and deployment of plan menus, examining how their value varies across operating conditions and how hubs can choose, expand, and construct their menus.

\begin{figure}[ht!]
\centering
\begin{subfigure}[t]{0.49\textwidth}
\centering
\includegraphics[width=\linewidth]{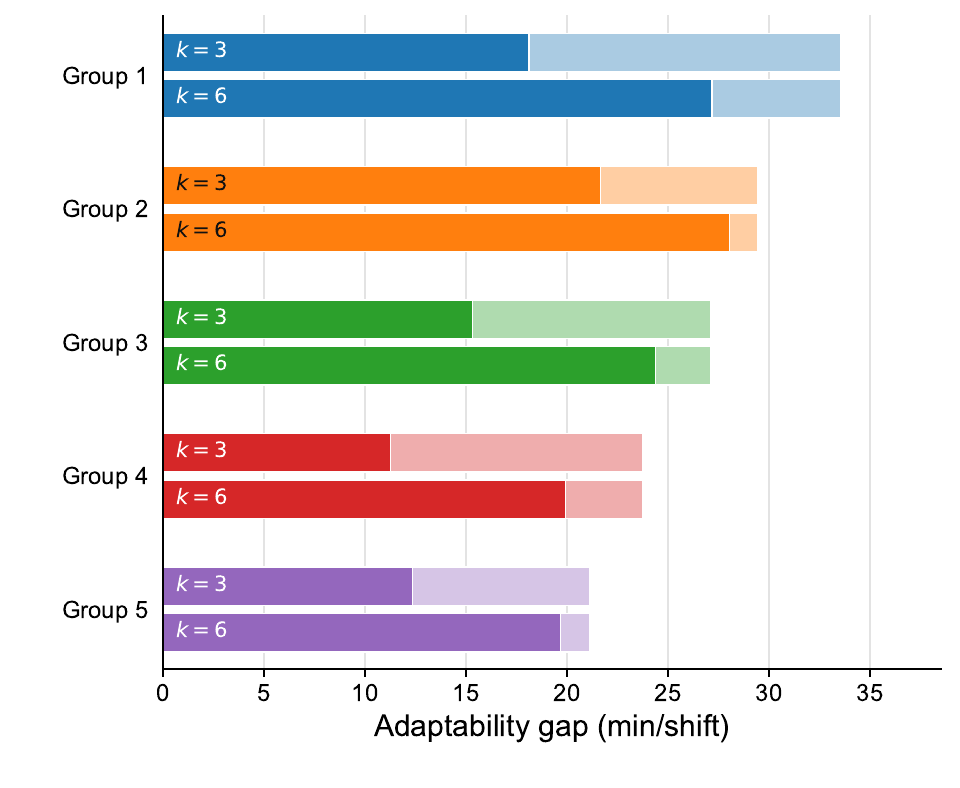}
\caption{Savings and remaining gap for $k=3$ and $k=6$.}
\label{fig:managerial-group-decomposition}
\end{subfigure}
\hfill
\begin{subfigure}[t]{0.49\textwidth}
\centering
\includegraphics[width=\linewidth]{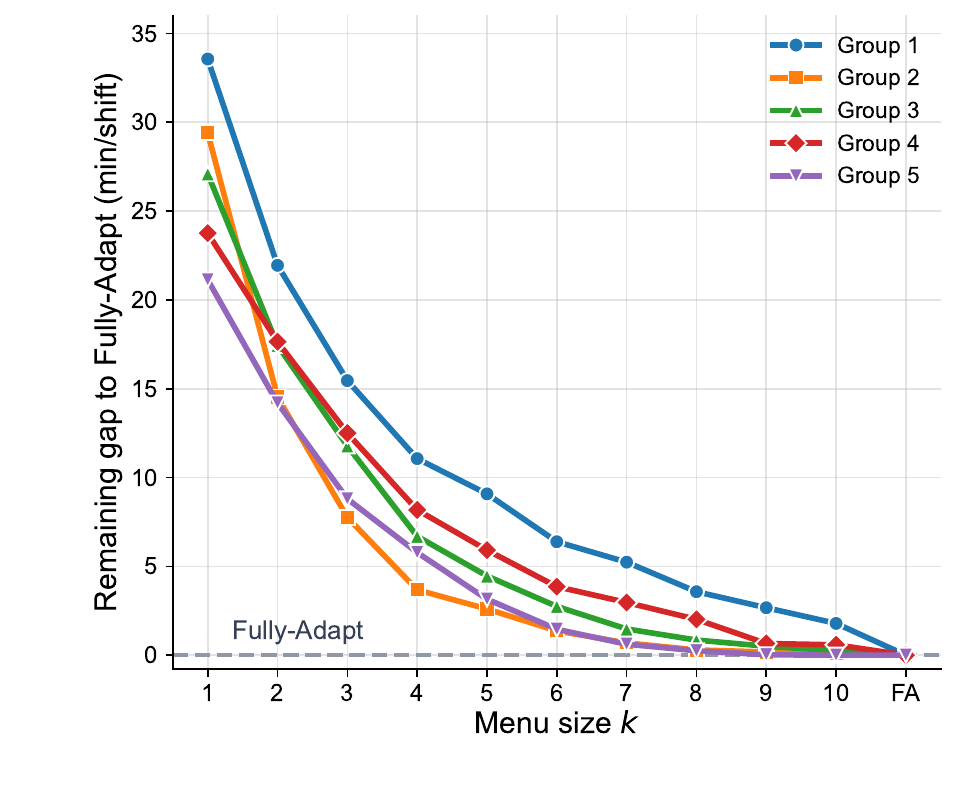}
\caption{Remaining gap as menu size increases.}
\label{fig:managerial-group-remaining-gap}
\end{subfigure}
\caption{Performance of \textsc{CG-Heuristic} menus by instance group, averaged over the three instances in each group. Stacked bars decompose the adaptability gap into sort-time savings and the remaining gap for $k=3$ and $k=6$; lines show the remaining gap as the allowed menu size increases.}
\label{fig:managerial-group-performance}
\end{figure}

\paragraph{Value of adaptability.}
The potential value of adapting assignment plans is not uniform across operating settings. Figure~\ref{fig:managerial-group-decomposition} shows that instance groups whose sorters serve fewer demand classes tend to have larger gaps between \textit{Non}-Adapt and \textit{Fully}-Adapt, indicating greater potential savings from adapting assignments to demand. The gap averages approximately $34$ minutes in Group~1, where there are fewer than eight demand classes per sorter on average, compared with $21$ minutes in Group~5, where there are more than $22$.

This pattern is consistent with a classical risk-pooling effect. When more demand classes share a sorter, class-level demand fluctuations have greater opportunity to offset one another, reducing the potential value of adapting assignments to realized demand. With fewer classes per sorter, workloads are more exposed to changes in individual classes, increasing this potential value. For hub managers, the number of demand classes per sorter may therefore provide a useful initial indication of the operating settings in which adaptability is likely to be most valuable. The extent to which a finite menu captures this potential depends on its size, which we consider next.

\paragraph{Selecting the menu size.}
Once multiple configurations are warranted, the remaining decision is how many plans to support. Figure~\ref{fig:managerial-group-remaining-gap} traces the menu value curve by showing how the remaining gap to \textit{Fully}-Adapt declines as the menu size increases. With six plans, the remaining gap ranges from approximately $1$ minute in Group~2 to $6$ minutes in Group~1. The reduction in this gap from $k$ to $k+1$ measures the incremental sort-time saving from adding one plan. Hub managers can weigh this saving against the local costs of configuration, validation, training, and ongoing support. The results therefore inform, rather than determine, the choice of $k$, which depends on the value curve and implementation costs in each setting.

\paragraph{Performance beyond the design scenarios.}
The preceding analysis evaluates the menus on the scenarios used in their design. We assess performance beyond this set by holding each menu fixed and evaluating all methods and menu sizes on a common set of $500$ additional demand realizations. These realizations are generated from the same class-level demand ranges observed in the carrier's historical records but are not used to design or optimize the menus. For each realization, the operation selects the plan that minimizes the busiest-sorter workload. Savings are measured relative to the fixed \textit{Non}-Adapt plan designed using the original scenario set. Table~\ref{tab:independent-performance} reports the resulting mean sort-time savings.

\begin{table}[ht!]
\centering
\caption{Mean sort-time savings (in minutes) relative to \textit{Non}-Adapt under unseen demand.}
\label{tab:independent-performance}
\small
\begin{tabular}{cccc}
\toprule
$k$ & \textsc{MIP-TL} & \textsc{CG-Heuristic} & \textsc{SR-Heuristic} \\
\midrule
 2 & 15.2 & 15.2 & 14.7 \\
 3 & 21.9 & 21.4 & 21.9 \\
 4 & 26.0 & 26.2 & 26.3 \\
 5 & 28.6 & 29.1 & 29.0 \\
 6 & 31.2 & 30.7 & 31.1 \\
 7 & 32.3 & 32.8 & 32.7 \\
 8 & 33.5 & 34.1 & 34.0 \\
 9 & 34.7 & 35.7 & 34.9 \\
10 & 35.5 & 36.2 & 35.8 \\
\bottomrule
\end{tabular}
\end{table}

Across the $15$ instances, every method and menu size produces positive average time-equivalent savings. At $k=6$, all three methods save approximately $31$ minutes on average, representing about $86\%$ of the savings obtained with ten plans. Moreover, the reported means differ by approximately one minute or less across methods at every $k$. Thus, the benefits extend beyond the representative scenarios used for menu construction, and the three methods provide comparable performance on independent realizations from the same demand model.

\paragraph{Constructing and expanding the menu.}
Given their similar solution quality and performance under unseen demand, the practical choice among the three methods turns primarily on their computational requirements and how they construct menus of different sizes. \textsc{MIP-TL} and \textsc{CG-Heuristic} construct each menu size independently, whereas \textsc{SR-Heuristic} generates them along a single refinement path. This structure provides a distinct operational advantage when a hub seeks to increase adaptability within the same planning cycle: the current menu can be expanded through targeted refinement while all plans not selected for refinement are carried forward. The expansion avoids a complete menu redesign and limits additional equipment configuration and workforce training to the newly introduced plans, while the retained plans remain ready for use.

\section{Conclusion}
\label{sec:conclusion}

This paper introduces $k$-plan flexibility for stochastic resource allocation: an
operation prepares a small menu of complete plans in advance and selects among them
once demand is observed. The concept provides intermediate levels of adaptability
between static planning and full reoptimization, linking the choice of operating
responses to the commitment required to prepare them in advance. In a parcel-sorting
case study, six plans recover nearly $90\%$ of the adaptability gap on the design
scenarios, about 24 minutes of sorting time per shift, and the savings over static
planning persist on realizations not used in menu construction. The proposed
heuristics build such menus at realistic scale and expand them one plan at a time.

Future research could improve solution quality, as a small optimality gap relative to
total expected cost may still constitute a substantial portion of the adaptability
gap, and extend the framework to settings where demand is only partially observed.

\bibliographystyle{unsrtnat}
\bibliography{references}

\newpage
\appendix
\section{Benchmark Formulations}
\label{app:benchmarks}

This appendix states the formulations of the two benchmark policies of Section~\ref{subsec:direct-formulation}.
\paragraph{Fully adaptive planning (\textit{Fully}-Adapt).}
When $k = |\Omega|$, formulation~\eqref{model:exact-MIP} decomposes across scenarios. For each $\omega\in\Omega$, the scenario subproblem is
\begin{subequations}
\label{model:fully-adapt}
\begin{align}
\min_{x,\,z_\omega}\quad & z_\omega \\
\text{s.t.}\quad
& x \in \mathcal{X},\\
& \sum_{v\in\mathcal{V}} d_{v\omega} x_{uv} \le z_\omega,
&& \forall u\in\mathcal{U},\\
& z_\omega \ge 0,
\end{align}
\end{subequations}
whose optimal value is $\beta_\omega$. The fully adaptive value is $\mathrm{OPT}_{\mathrm{Full}} = \mathrm{OPT}(|\Omega|)=  \sum_{\omega\in\Omega} p_\omega \beta_\omega$.

\paragraph{Static planning (\textit{Non}-Adapt).}
When $k = 1$, the plan-selection variables are redundant and the formulation reduces to a single assignment plan evaluated across all scenarios:
\begin{subequations}
\label{model:non-adapt}
\begin{align}
\min_{x,\,z}\quad
& \sum_{\omega\in\Omega} p_\omega z_\omega \\
\text{s.t.}\quad
& x \in \mathcal{X},\\
& \sum_{v\in\mathcal{V}} d_{v\omega} x_{uv} \le z_\omega,
&& \forall u\in\mathcal{U},\ \omega\in\Omega,\\
& z_\omega \ge 0, && \forall \omega\in\Omega.
\end{align}
\end{subequations}
Its optimal value is $\mathrm{OPT}_{\mathrm{Non}} = \mathrm{OPT}(1)$.

\section{CG-Heuristic Formulations and Pseudocode}
\label{app:cg-heuristic}

This appendix states the subproblems and the complete procedure of \textsc{CG-Heuristic}. As in Section~\ref{sec:approaches}, $\mathcal L$ denotes the plan library and $\mathcal S'$ the restricted family of scenario groups.

\paragraph{Standard pricing.}
Let $\rho_\omega\geq0$ and $\mu\leq0$ denote the RMP dual multipliers associated with the coverage and cardinality constraints. Let $\bar D_\omega$ denote the sum of the $n$ largest class demands in scenario $\omega$, which bounds the workload assigned to any sorter. The following MIP implements pricing: $y_\omega$ indicates whether scenario $\omega$ belongs to the priced group, and $z_\omega$ represents its workload under the common plan:
\begin{subequations}
\label{model:pricing-mip}
\begin{align}
\mathrm{rc}^\star:=\min_{x,y,z}\quad
& -\mu+\sum_{\omega\in\Omega}
\bigl(p_\omega z_\omega-\rho_\omega y_\omega\bigr)
\\
\text{s.t.}\quad
& \sum_{v\in\mathcal V}d_{v\omega}x_{uv}
\leq z_\omega+\bar D_\omega(1-y_\omega),
&& \forall\,u\in\mathcal U,\ \omega\in\Omega,
\\
& z_\omega\geq\beta_\omega y_\omega,
&& \forall\,\omega\in\Omega,
\\
& x\in\mathcal X,\quad
y_\omega\in\{0,1\},\quad z_\omega\geq0,
&& \forall\,\omega\in\Omega.
\end{align}
\end{subequations}
A solution with $\mathrm{rc}^\star<0$ identifies an improving column with plan $x$ and scenario group $S=\{\omega\in\Omega:y_\omega=1\}$.

\paragraph{Menu recovery.}
The menu-recovery IP selects the minimum-cost menu supported by the current library. For each plan $x\in\mathcal L$, the binary variable $s_x$ selects $x$ into the menu, and $y_\omega^x$ assigns scenario $\omega$ to it:
\begin{subequations}
\label{model:menu-recovery}
\begin{align}
\min_{s,y}\quad
& \sum_{\omega\in\Omega}\sum_{x\in\mathcal L} p_\omega\,\phi(x,\omega)\,y_\omega^x
\\
\text{s.t.}\quad
& \sum_{x\in\mathcal L}y_\omega^x=1,
&& \forall\,\omega\in\Omega,
\\
& y_\omega^x\leq s_x,
&& \forall\,x\in\mathcal L,\ \omega\in\Omega,
\\
& \sum_{x\in\mathcal L}s_x\leq k,
\\
& s_x\in\{0,1\},\quad y_\omega^x\in\{0,1\},
&& \forall\,x\in\mathcal L,\ \omega\in\Omega.
\end{align}
\end{subequations}
The solution provides a feasible incumbent menu over the current library, and each selected plan $x$ with a nonempty assigned group defines a menu-induced template $T_x:=\{\omega\in\Omega: y_\omega^x=1\}$. The same formulation, solved over the final plan library, performs the final menu selection; selecting among library plans rather than generated columns allows every scenario to be reassigned freely across the selected plans, so the resulting menu is at least as good as any integer solution of the RMP restricted to $\mathcal S'$.

\paragraph{Targeted pricing.}
For a template $T$, define the agreement $\operatorname{sim}_T(y):=\sum_{\omega\in T}y_\omega-\sum_{\omega\notin T}y_\omega$ over the membership variables of formulation~\eqref{model:pricing-mip}; maximizing it maximizes the number of membership decisions that agree with $T$. Let $g^{\mathrm{std}}$ denote the reduced-cost improvement achieved by standard pricing in the current iteration. Given a prescribed fraction $\eta\in(0,1]$, targeted pricing solves two stages over the feasible region of formulation~\eqref{model:pricing-mip}: the first stage maximizes $\operatorname{sim}_T(y)$ subject to a reduced cost of at most $-\eta\,g^{\mathrm{std}}$, and the second stage fixes the achieved agreement and minimizes the reduced cost.

\begin{algorithm}[H]
\caption{Column-Generation Heuristic (\textsc{CG-Heuristic})}
\label{alg:CG}
\begin{algorithmic}[1]
\REQUIRE Menu size $k$, improvement fraction $\eta\in(0,1]$, tolerance $\varepsilon>0$, time limits
\STATE Initialize the plan library $\mathcal L$ and the restricted family $\mathcal S'$; set $\mathrm{LB}\leftarrow\mathrm{OPT}_{\mathrm{Full}}$
\REPEAT
\STATE Solve the RMP over $\mathcal S'$; record its value $\theta$ and duals $(\rho,\mu)$
\STATE Solve standard pricing~\eqref{model:pricing-mip} for an improving column and a valid lower bound $\underline{\mathrm{rc}}$ on the minimum reduced cost; set $\mathrm{LB}\leftarrow\max\bigl\{\mathrm{LB},\ \theta+k\min\{0,\underline{\mathrm{rc}}\}\bigr\}$
\STATE Solve the menu-recovery IP~\eqref{model:menu-recovery} over $\mathcal L$; update the incumbent menu and record its groups as templates
\STATE Solve targeted pricing for each template in parallel
\STATE Add the generated plans to $\mathcal L$ and their columns to $\mathcal S'$
\UNTIL{the time or iteration limit is reached or the standard-pricing improvement falls below $\varepsilon$}
\STATE Solve the menu-selection IP~\eqref{model:menu-recovery} over the final library and update the incumbent menu
\RETURN the incumbent menu and the lower bound $\mathrm{LB}$
\end{algorithmic}
\end{algorithm}

\section{SR-Heuristic Pseudocode}
\label{app:sr-heuristic}

This appendix states the complete procedure of \textsc{SR-Heuristic}. Throughout, $\mathcal M$ denotes the current menu, $S_\ell$ the scenarios assigned to plan $x^\ell$ under the least-cost assignment, and
$$
\widehat L_\ell=\sum_{\omega\in S_\ell}p_\omega\bigl(\phi(x^\ell,\omega)-\beta_\omega\bigr)
$$
the contribution of group $S_\ell$ to the menu's gap from \textit{Fully}-Adapt, with the scenario optima $(\beta_\omega)_{\omega\in\Omega}$ computed in preprocessing. Refitting a plan solves \textit{Non}-Adapt on the group it serves, and scenarios are reassigned to their least-cost plans after every menu change.

\begin{algorithm}[H]
\caption{Sequential-Refinement Heuristic (\textsc{SR-Heuristic})}
\label{alg:SR}
\begin{algorithmic}[1]
\REQUIRE Menu size $k$, scenario optima $(\beta_\omega)_{\omega\in\Omega}$, time limits
\STATE Solve $2$-Adapt on $\Omega$ for the initial menu $\mathcal M$; refit its two plans; record $\mathcal M_2\leftarrow\mathcal M$
\WHILE{$|\mathcal M|<k$}
\STATE Select the group $S_{\ell^\star}$ with the largest gap contribution $\widehat L_{\ell^\star}$
\STATE Solve $2$-Adapt on $S_{\ell^\star}$ and replace $x^{\ell^\star}$ by the two resulting plans
\STATE Refit the two new plans
\STATE Record $\mathcal M_{|\mathcal M|}\leftarrow\mathcal M$
\ENDWHILE
\RETURN $\mathcal M_2,\ldots,\mathcal M_k$
\end{algorithmic}
\end{algorithm}

The restricted solves are time limited, so an update is retained only if every plan remains in use and the menu's expected cost does not increase; otherwise the incumbent menu is kept.

\section{Solver Settings}
\label{app:solver-settings}

Table~\ref{tab:solver-settings} reports the time limits by
optimization subproblem; the same limits are used for every
occurrence of a subproblem across the test bed.

\begin{table}[ht!]
\centering
\caption{Time limits by optimization subproblem.}
\label{tab:solver-settings}
\small
\renewcommand{\arraystretch}{1.2}
\begin{tabular}{@{}p{0.24\textwidth}p{0.32\textwidth}p{0.36\textwidth}@{}}
\toprule
\textbf{Subproblem} & \textbf{Used in} & \textbf{Time limit} \\
\midrule
\textit{Non}-Adapt solve
& Static benchmark; \textsc{SR-Heuristic} refits
& $7{,}200$ seconds for the benchmark; $120$ seconds per refit, with
at most three refit passes \\
\textit{Fully}-Adapt scenario subproblem
& Fully adaptive benchmark; scenario optima $\beta_\omega$
& No time limit \\
Strengthened direct MIP
& \textsc{MIP-TL}; CG initialization
& $7{,}200$ seconds per \textsc{MIP-TL} cell; $600$ seconds for CG
initialization \\
$2$-Adapt solve
& \textsc{SR-Heuristic} initialization and refinements
& $600$ seconds for the initialization; $300$ seconds per
refinement \\
Standard pricing
& CG loop
& $120$ seconds per call \\
Template pricing
& CG targeted searches
& $120$ seconds per template \\
\bottomrule
\end{tabular}
\end{table}

The column-generation loop is limited to $7{,}200$ seconds and at
most $500$ iterations; it terminates early once the reduced-cost
improvement falls below $10^{-6}$, and each template search retains
at least a $0.10$ fraction of the standard-pricing improvement.
Beyond the time limits, we adjust only a few Gurobi parameters: the
strengthened direct MIP and the pricing problems use elevated
\texttt{Cuts}, \texttt{Symmetry}, \texttt{Presolve}, and
\texttt{Heuristics} settings and a menu-size-dependent
\texttt{MIPFocus}, while the \textsc{SR-Heuristic} subproblems remain
close to the solver's defaults. All runs enable \texttt{NodefileStart}
to limit memory use. The two benchmark solves use a relative optimality tolerance (\texttt{MIPGap}) of $10^{-3}$; all remaining parameters retain their Gurobi defaults.

\section{Comparison of the Lower Bounds}
\label{app:bound-comparison}

Table~\ref{tab:gaps-by-bound} compares the three lower bounds using
the mean optimality gap they produce for each solution method.

\begin{table}[ht!]
\centering
\caption{Mean optimality gap (\%) of each solution method under each
valid lower bound, averaged across the $15$ test instances. Smaller
values indicate tighter lower bounds.}
\label{tab:gaps-by-bound}
\small
\begin{tabular}{clccc}
\toprule
& & \multicolumn{3}{c}{\textbf{Lower-bound source}} \\
\cmidrule(lr){3-5}
$k$
& \textbf{Solution method}
& \textit{Fully}-Adapt
& \textsc{MIP-TL} bound
& \textsc{CG-Heuristic} bound \\
\midrule
2 & \textsc{MIP-TL}
  & 5.60 & \textbf{3.34} & 4.22 \\
  & \textsc{CG-Heuristic}
  & 5.13 & \textbf{2.85} & 3.74 \\
  & \textsc{SR-Heuristic}
  & 4.89 & \textbf{2.60} & 3.50 \\
\midrule
3 & \textsc{MIP-TL}
  & 3.79 & 3.49 & \textbf{3.25} \\
  & \textsc{CG-Heuristic}
  & 3.49 & 3.19 & \textbf{2.94} \\
  & \textsc{SR-Heuristic}
  & 3.40 & 3.10 & \textbf{2.85} \\
\midrule
4 & \textsc{MIP-TL}
  & 2.71 & 2.64 & \textbf{2.41} \\
  & \textsc{CG-Heuristic}
  & 2.26 & 2.20 & \textbf{1.96} \\
  & \textsc{SR-Heuristic}
  & 2.28 & 2.22 & \textbf{1.98} \\
\midrule
5 & \textsc{MIP-TL}
  & 2.11 & 2.09 & \textbf{1.97} \\
  & \textsc{CG-Heuristic}
  & 1.65 & 1.63 & \textbf{1.51} \\
  & \textsc{SR-Heuristic}
  & 1.62 & 1.61 & \textbf{1.49} \\
\midrule
6 & \textsc{MIP-TL}
  & \textbf{1.54} & \textbf{1.54} & \textbf{1.54} \\
  & \textsc{CG-Heuristic}
  & \textbf{1.07} & \textbf{1.07} & \textbf{1.07} \\
  & \textsc{SR-Heuristic}
  & \textbf{1.14} & \textbf{1.14} & \textbf{1.14} \\
\midrule
8 & \textsc{MIP-TL}
  & \textbf{1.24} & \textbf{1.24} & \textbf{1.24} \\
  & \textsc{CG-Heuristic}
  & \textbf{0.50} & \textbf{0.50} & \textbf{0.50} \\
  & \textsc{SR-Heuristic}
  & \textbf{0.53} & \textbf{0.53} & \textbf{0.53} \\
\midrule
10 & \textsc{MIP-TL}
   & \textbf{1.03} & \textbf{1.03} & \textbf{1.03} \\
   & \textsc{CG-Heuristic}
   & \textbf{0.21} & \textbf{0.21} & \textbf{0.21} \\
   & \textsc{SR-Heuristic}
   & \textbf{0.25} & \textbf{0.25} & \textbf{0.25} \\
\bottomrule
\end{tabular}
\end{table}

The strengthened \textsc{MIP-TL} bound produces the smallest mean
gaps at $k=2$, whereas the \textsc{CG-Heuristic} bound produces the
smallest mean gaps for $k=3$--$5$. For $k\geq6$, the three bounds
produce the same mean gaps. Thus, neither computational bound is
uniformly tighter across all menu sizes.

\section{Effect of the \textsc{MIP-TL} Strengthening}
\label{app:mip-strengthening}

\textsc{MIP-TL} uses the strengthening of Proposition~\ref{prop:strengthened-linking} throughout the computational study. To assess its effect, we also solve the original formulation under the same time limit. In the implementation, we further replace $D_\omega$ with $\bar{D}_\omega$, the sum of the $n$ largest class demands in scenario $\omega$, which bounds the workload of any sorter.
Table~\ref{tab:strengthening} compares the two variants at selected menu sizes.

\begin{table}[ht!]
\centering
\caption{\textsc{MIP-TL} with and without the strengthening,
averaged across the $15$ test instances. The relative gap is
$(v-\underline v)/v$ and is computed before averaging.}
\label{tab:strengthening}
\small
\begin{tabular}{ccccccc}
\toprule
& \multicolumn{2}{c}{\textbf{Incumbent}}
& \multicolumn{2}{c}{\textbf{Lower bound}}
& \multicolumn{2}{c}{\textbf{Relative gap (\%)}} \\
\cmidrule(lr){2-3}
\cmidrule(lr){4-5}
\cmidrule(lr){6-7}
$k$
& Original & Strength.
& Original & Strength.
& Original & Strength. \\
\midrule
 2 & $4{,}702$ & $4{,}702$ & $4{,}444$ & $4{,}552$ & $5.6$  & $3.3$ \\
 3 & $4{,}627$ & $4{,}618$ & $3{,}442$ & $4{,}462$ & $25.7$ & $3.5$ \\
 4 & $4{,}581$ & $4{,}567$ & $3{,}113$ & $4{,}454$ & $31.8$ & $2.6$ \\
 6 & $4{,}525$ & $4{,}514$ & $2{,}153$ & $4{,}451$ & $51.6$ & $1.5$ \\
 8 & $4{,}512$ & $4{,}500$ & $2{,}084$ & $4{,}451$ & $53.0$ & $1.2$ \\
10 & $4{,}495$ & $4{,}493$ & $2{,}067$ & $4{,}451$ & $53.1$ & $1.0$ \\
\bottomrule
\end{tabular}
\end{table}

The strengthening reduces the incumbent values by only $0.2\%$ on average; its principal effect is on the lower bound. Without the strengthening, the mean relative gap increases from $5.6\%$ at $k=2$ to $53.1\%$ at $k=10$. With the strengthening, it never exceeds $3.5\%$ and averages $2.0\%$. At $k=2$, the strengthened bound also improves on the \textit{Fully}-Adapt bound by $2.4\%$ on average.

\end{document}